\documentclass[10pt]{amsart}

\usepackage{amsmath,amssymb,amsfonts}
\usepackage{amsthm}
\usepackage{appendix}
\usepackage{xcolor}
\usepackage{physics}
\usepackage{bbm}
\usepackage[a4paper,margin=3cm]{geometry}
\usepackage[colorlinks=true,citecolor=red,linkcolor=blue]{hyperref}
\usepackage{fancyhdr}

\numberwithin{equation}{section}

\theoremstyle{plain}
\newtheorem{theorem}{Theorem}[section]

\newtheorem{proposition}[theorem]{Proposition}
\newtheorem{lemma}[theorem]{Lemma}

\newtheorem{corollary}[theorem]{Corollary}

\theoremstyle{definition}
\newtheorem{definition}[theorem]{Definition}
\newtheorem{example}[theorem]{Example}

\theoremstyle{remark}

\newcommand{\thmref}[1]{Theorem~\ref{#1}}
\newcommand{\secref}[1]{Section~\ref{#1}}
\newcommand{\appref}[1]{Appendix~\ref{#1}}
\newcommand{\lemref}[1]{Lemma~\ref{#1}}
\newcommand{\defref}[1]{Definition~\ref{#1}}
\newcommand{\propref}[1]{Proposition~\ref{#1}}

\newcommand{\corref}[1]{Corollary~\ref{#1}}
\newcommand{\exref}[1]{Example~\ref{#1}}

\newcommand{\A}{\mathcal{A}}
\newcommand{\R}{\mathbb{R}}
\newcommand{\I}{\mathcal{I}}
\newcommand{\U}{\mathcal{U}}
\newcommand{\F}{\mathcal{F}}
\newcommand{\G}{\mathcal{G}}
\newcommand{\B}{\mathcal{B}}
\newcommand{\V}{\mathcal{V}}
\newcommand{\N}{\mathbb{N}}
\newcommand{\M}{\mathcal{M}}
\newcommand{\E}{\mathcal{E}}

\newcommand{\e}{\mathrm{e}}
\newcommand{\Q}{\mathbb{Q}}
\newcommand{\calis}{\mathcal{S}}
\newcommand{\ind}{\mathbbm{1}}
\newcommand{\ent}{\mathrm{h}}
\newcommand{\pres}{\mathrm{P}}
\newcommand{\prob}{\mathbb{P}}
\newcommand{\tp}{\mathrm{top}}
\newcommand{\id}{\mathrm{id}}

\newcommand{\probinte}{\dd\prob(\omega)}
\newcommand{\supnorm}[1]{\Vert #1 \Vert_{\infty}}
\newcommand{\onenorm}[1]{\Vert #1 \Vert_{1}}
\newcommand{\almost}{\prob\text{-a.e. }\omega\in\Omega}
\newcommand{\bfU}{\mathbf{U}}
\newcommand{\bfV}{\mathbf{V}}

\newcommand{\spa}{\mathrm{span}}
\newcommand{\introtation}{(\underline{\alpha},\overline{\alpha})}

\DeclareMathOperator{\diam}{\mathrm{diam}}
\DeclareMathOperator*{\esssup}{\mathrm{ess}\sup}

\DeclareMathOperator{\inter}{\mathrm{int}}
\DeclareMathOperator{\dom}{\mathrm{dom}}

\begin{document}
\title{Nonlinear thermodynamic formalism and entropy spectra for random dynamical systems}
\author{Cunyi Nan}
\date{\today}
\address{Graduate School of Mathematics, Nagoya University,
Furocho, Chikusa-ku, Nagoya, 464-8602, Japan}
\email{cunyi.nan.h5@math.nagoya-u.ac.jp}
\begin{abstract}
    We develop a nonlinear thermodynamic formalism for continuous random dynamical systems with finite fiber topological entropy over an invertible ergodic base. Assuming either the abundance of ergodic measures or convexity of the nonlinearity, we establish a variational principle and express the nonlinear fiber pressure almost surely via the fiber Bowen entropy of Birkhoff level sets. We prove a conditional variational principle and characterize nonlinear equilibrium states. Under the abundance property, nonlinear and classical pressures recover the same upper semicontinuous envelope of the entropy spectrum, though we construct distinct spectra with identical nonlinear pressures.
\end{abstract}
\maketitle
\section{Introduction}
Motivated by mean-field models in statistical mechanics, R. Leplaideur and F. Watbled \cite{leplaideur,leplaideur2} introduced quadratic pressure and studied its equilibrium states. J. Buzzi, B. Kloeckner, and R. Leplaideur \cite{buzzi} developed a general nonlinear thermodynamic formalism, and L. Barreira and C. Holanda \cite{barreira} treated several observables. For a single observable $\varphi$, a continuous function $F\colon\R\to\R$ assigns the weight $\exp(nF(S_{n}\varphi/n))$ to an orbit segment of length $n$. The linear choice $F=\id$ recovers the classical pressure of $\varphi$,  while nonlinear choices can favor averages close to a prescribed value. Extensions include flows \cite{barreira1}, weighted and local pressures \cite{yang,zhu3}, and almost additive potentials \cite{mi}.

In the classical setting, multifractal analysis relates the topological entropy of Birkhoff level sets to the entropies of invariant measures satisfying prescribed integral constraints. Conditional variational principles and their connections with thermodynamic formalism have been extensively studied in \cite{barreira2,barreira3,takens,climenhaga2}. In random dynamics, the variational principle for fiber pressure involves invariant measures with a prescribed marginal on the base \cite{bogen1,kifer1}. Fixing the average of $\varphi$ imposes a second constraint. A conditional variational principle identifies the supremum of the entropies under both constraints with the Bowen entropy of the corresponding level set in a typical fiber. D.-J. Feng and L. Shu \cite{feng} studied conditional Birkhoff averages, and B. B\'{a}r\'{a}ny, M. Rams, and R. Shi \cite{barany} proved such a principle for weighted averages in a symbolic setting. N. Liu and X. Liu \cite{liuliu} established a fiberwise version for skew products over a uniquely ergodic base with topologically mixing Anosov dynamics on the fibers.

Rotation theory provides a framework for studying how entropy varies with the prescribed average \cite{geller,jenkinson}. In this setting, T. Kucherenko \cite{kucherenko} expressed nonlinear pressure in terms of localized topological entropy. The latter measures the exponential growth of separated sets of orbit segments whose finite-time averages lie near a prescribed vector.

In this paper, we study the relation between nonlinear fiber pressure and the Bowen entropy of exact Birkhoff level sets in typical fibers. We address two questions. Can nonlinear fiber pressure be expressed in terms of the entropy spectrum without assuming a conditional variational principle? Conversely, how much of the spectrum can be recovered from the family of nonlinear pressures?

Let $f$ be a continuous random dynamical system on a compact metric space $(X,d)$ over an invertible ergodic base $(\Omega,\F,\prob,\theta)$. Assume that $f$ has finite fiber topological entropy and set $J=\Omega\times X$. For $\varphi\in L_{\prob}^{\infty}(\Omega,C(X))$ and continuous $F\colon\R\to\R$, write $\pres_{F}(f,\varphi)$ for the resulting \emph{nonlinear fiber topological pressure} and $\pres(q)=\pres(f,q\varphi)$ for the classical fiber pressure function. For probability measures $\mu\in\M_{\prob}(f)$ invariant under the skew product with marginal $\prob$, write $R_{\varphi}=\{\int_{J}\varphi\,\dd\mu\colon\mu\in\M_{\prob}(f)\}$ and $\ent(\alpha)=\sup\{h_{\mu}(f)\colon\mu\in\M_{\prob}(f),\int_{J}\varphi\,\dd\mu=\alpha\}$. Write $\ent_{e}(\alpha)$ for the corresponding supremum restricted to ergodic measures, with the convention $\sup\varnothing=-\infty$. Let $\E_{\omega}(\alpha)$ denote the fiber Bowen entropy of the fiber Birkhoff level set $B_{\omega}(\alpha)=\{x\in X\colon\lim_{n\to\infty}S_{n}\varphi_{\omega}(x)/n=\alpha\}$, with value $-\infty$ for the empty set.

We say that the pair $(f,\varphi)$ has \emph{an abundance of ergodic measures} if for every $\mu\in\M_{\prob}(f)$, $h<h_{\mu}(f)$ and $\epsilon>0$, there is an ergodic $\nu\in\M_{\prob}^{e}(f)$ with the same marginal such that $h<h_{\nu}(f)$ and $|\int_{J}\varphi\,\dd\nu-\int_{J}\varphi\,\dd\mu|<\epsilon$. For brevity, we refer to this property as the \emph{abundance property}. Our first result is the \emph{nonlinear variational principle} proved in \thmref{vp}.
\begin{theorem}[Nonlinear variational principle]\label{main1}
    Suppose that either the pair $(f,\varphi)$ has an abundance of ergodic measures or $F$ is convex. Then \[\pres_{F}(f,\varphi)=\sup_{\mu\in\M_{\prob}(f)}\left\{h_{\mu}(f)+F\left(\int_{J}\varphi\,\dd\mu\right)\right\}=\sup_{\mu\in\M_{\prob}^{e}(f)}\left\{h_{\mu}(f)+F\left(\int_{J}\varphi\,\dd\mu\right)\right\}.\]
\end{theorem}
Differentiability of $\pres$ alone implies the abundance property even without upper semicontinuity of the entropy map (\thmref{aem}). We also characterize this property by the concavity of the upper semicontinuous envelope of the ergodic entropy function (\corref{abundanceproperty}). Grouping measures by their averages reduces the optimization problem of $\F_{F}=\ent+F$ on $R_{\varphi}$ (\propref{nonlinearspectrum}). We establish existence and characterization results for nonlinear equilibrium states and relate them to classical equilibrium states (\propref{existence}, \propref{characterization} and \thmref{equilibriumstate}). In particular, if the pair $(f,\varphi)$ is \emph{$C^{1}$-regular} and $F\in C^{1}$ is concave on $R_{\varphi}$, the nonlinear equilibrium state is unique and ergodic \thmref{C1regular}.

To pass from invariant measures to level sets, we introduce \emph{nonlinear fiber Bowen pressure} $\pres_{F}(Z,\omega,\varphi)$ for arbitrary $Z\subseteq X$. Our construction builds on the work of R. Bowen \cite{bowen} and Ya. B. Pesin and B. S. Pitskel' \cite{pesin} on noncompact sets, the nonlinear construction of B. Ding and T. Wang \cite{ding}, and related fiberwise constructions \cite{stadlbauer,liuliu}. On the whole fiber this pressure agrees almost surely with $\pres_{F}(f,\varphi)$ under the hypotheses of \thmref{main1} (\propref{identity}). For Birkhoff level sets we obtain the following \emph{conditional variational principle}; see \lemref{lem} and \thmref{spectrum}.
\begin{theorem}[Conditional variational principle]\label{main2}
    For $\almost$, we have $B_{\omega}(\alpha)=\varnothing$ for every $\alpha\notin R_{\varphi}$. Suppose further that the entropy map is upper semicontinuous and $\pres$ is differentiable on $\R$. Then for each $\alpha\in R_{\varphi}$, we have $B_{\omega}(\alpha)\neq\varnothing$ and \[\E_{\omega}(\alpha)=\ent(\alpha)=\inf_{q\in\R}\{\pres(q)-q\alpha\}\] for $\almost$.
\end{theorem}
Neither regularity assumption in \thmref{main2} is needed to recover nonlinear fiber pressure from the entropy spectrum. In fact, the following representation remains valid even when the conditional variational principle fails at an interior point of the rotation interval; see \exref{ex}. The key observation is that the upper bound holds simultaneously at all levels, whereas the lower bound requires only a countable sequence of averages of ergodic measures.
\begin{theorem}[Multifractal representation of nonlinear fiber pressure]\label{main3}
    Suppose that either the pair $(f,\varphi)$ has an abundance of ergodic measures or $F$ is convex. Then
    \[\pres_{F}(f,\varphi)=\sup_{\alpha\in R_{\varphi}}\{\ent(\alpha)+F(\alpha)\}=\sup_{\alpha\in R_{\varphi}}\{\E_{\omega}(\alpha)+F(\alpha)\}=\sup_{\alpha\in R_{\varphi}}\pres_{F}(B_{\omega}(\alpha),\omega,\varphi)\] for $\almost$.
\end{theorem}
We next consider the converse problem of recovering the entropy spectrum from pressure. Classical pressure is closely related to the concave hull of the spectrum \cite{climenhaga}. A natural question is whether allowing arbitrary continuous nonlinearity yields additional information. For a bounded-above function $g$ on $R_{\varphi}$, denote by $\widetilde{g}$ its upper semicontinuous envelope and by $\overline{g}$ the infimum of such upper semicontinuous and concave functions not less than $g$.
\begin{theorem}[Recovery of the upper semicontinuous envelope]
    For $\almost$, the following statements hold for every $\alpha\in R_{\varphi}$.

    (1) Under the standing assumptions,
    \[\overline{\E}_{\omega}(\alpha)=\inf_{q\in\R}\{\pres(q)-q\alpha\}.\]

    (2) If the pair $(f,\varphi)$ has an abundance of ergodic measures, then
    \[\widetilde{\E}_{\omega}(\alpha)=\inf_{F\in C(R_{\varphi})}\{\pres_{F}(f,\varphi)-F(\alpha)\}=\inf_{q\in\R}\{\pres(q)-q\alpha\}.\]
\end{theorem}
Replacing $\E_{\omega}$ with $\ent$ and $\ent_{e}$, the equality also holds. Thus, the classical fiber pressure determines the entire nonlinear pressure family under the abundance property, and both recover the same upper semicontinuous envelope of the entropy spectrum. In \exref{ex}, we construct two continuous observables on the same dynamical system with identical nonlinear pressures for every continuous $F$, but with distinct entropy spectra. For $F(t)=-t^{2}$, only one admits an equilibrium state. The example also shows a nonlinear equilibrium state may exist even when no ergodic equilibrium state exists.

The paper is organized as follows. After the preliminaries in \secref{sec2}, we prove the nonlinear variational principle in \secref{sec3} and study equilibrium states in \secref{sec4}. \secref{sec5} develops fiber Bowen pressure and establishes the representation and inversion formulas for the entropy spectrum. \appref{appendix} gives the ergodic decomposition of fiber measure-theoretic entropy.

\section{Preliminaries}\label{sec2}
Let $(\Omega,\F,\prob,\theta)$ be an invertible ergodic measure-preserving system on a complete Lebesgue probability space and let $(X,d)$ be a compact metric space with Borel $\sigma$-algebra $\B$. A continuous random dynamical system $f=\{f_\omega\}_{\omega\in\Omega}$ consists of maps $f_{\omega}\colon X\to X$ such that $(\omega,x)\mapsto f_{\omega}(x)$ is measurable with respect to the product $\sigma$-algebra $\F\otimes\B$, and $x\mapsto f_{\omega}(x)$ is continuous on $X$ for $\almost$. Write $f_{\omega}^{n}:=f_{\theta^{n-1}\omega}\circ\cdots\circ f_{\theta\omega}\circ f_{\omega}$ and $f_{\omega}^{0}=\id$. The associated skew-product map on $J:=\Omega\times X$ is given by $\Theta(\omega,x):=(\theta\omega,f_{\omega}x)$.

Let $\M_{\prob}(J)$ denote the set of probability measures on $J$ with marginal $\prob$ on $\Omega$. Its $\Theta$-invariant and ergodic invariant members form $\M_{\prob}(f)$ and $\M_{\prob}^{e}(f)$, respectively. Each $\mu\in\M_{\prob}(J)$ admits a disintegration $\dd\mu(\omega,x)=\dd\mu_{\omega}(x)\,\dd\prob(\omega)$ for $(\omega,x)\in J$. Let $L_{\prob}^{1}(\Omega,C(X))$ denote the Banach space of measurable functions $g\colon J\to\R$ with continuous fiber sections $g_{\omega}:=g(\omega,\cdot)$ for $\almost$, equipped with the norm $\onenorm{g}:=\int_{\Omega}\supnorm{g_{\omega}}\,\probinte<\infty$. We identify functions that agree almost surely as $C(X)$-valued maps. The subspace $L_{\prob}^{\infty}(\Omega,C(X))$ consists of those $g$ with $\supnorm{g}:=\esssup_{\omega\in\Omega}\supnorm{g_\omega}<\infty$.

The space $\M_{\prob}(J)$ is compact and convex in the weak$^*$ topology induced by $L_{\prob}^{1}(\Omega,C(X))$. This topology is metrizable by separability. The pushforward $\Theta_{*}$ preserves $\M_{\prob}(J)$ and is weak$^*$ continuous. Its fixed-point set $\M_{\prob}(f)$ is nonempty, compact and convex \cite[Lemma 2.1]{kifer1}.

Define $\G:=\pi_{\Omega}^{-1}\F$. For $\mu\in\M_{\prob}(f)$, the measure-theoretic entropy of $f$ is defined by \[h_{\mu}(f):=h_{\mu}(\Theta\mid\G)=\sup_{\xi}\lim_{n\to\infty}\frac{1}{n}\int_{\Omega}H_{\mu_\omega}\left(\bigvee_{i=0}^{n-1}(f_{\omega}^{i})^{-1}\xi_{\theta^{i}\omega}\right)\,\probinte,\] where the supremum is taken over all finite measurable partitions $\xi$ of $J$, and $\xi_{\omega}$ is the induced partition of the fiber. \appref{appendix} gives its ergodic decomposition. The entropy map $\mu\mapsto h_{\mu}(f)$ is affine \cite[Lemma 5.3]{wang}.

For $n\ge1$, define the Bowen metric and the corresponding open ball by \[d_{n}^{\omega}(x,y):=\max\{d(f_{\omega}^{i}(x),f_{\omega}^{i}(y))\colon i=0,1,\ldots,n-1\}\] and $B_{n}^{\omega}(x,\epsilon):=\{y\in X\colon d_{n}^{\omega}(x,y)<\epsilon\}$. A subset $E\subset X$ is $(\omega,n,\epsilon)$-separated if $d_{n}^{\omega}(x,y)>\epsilon$ for distinct $x,y\in E$, and a subset $F\subset X$ is $(\omega,n,\epsilon)$-spanning if for each $x\in X$ there exists $y\in F$ such that $d_{n}^{\omega}(x,y)\le\epsilon$. For $\varphi\in L_{\prob}^{1}(\Omega,C(X))$, define
\[Q_{n}(f,\omega,\varphi,\epsilon):=\inf\left\{\sum_{x\in F_n}\e^{S_{n}\varphi_{\omega}(x)}\colon F_n\text{ is an $(\omega,n,\epsilon)$-spanning set of }X\right\},\]
\[P_{n}(f,\omega,\varphi,\epsilon):=\sup\left\{\sum_{x\in E_n}\e^{S_{n}\varphi_{\omega}(x)}\colon E_n\text{ is an $(\omega,n,\epsilon)$-separated set of }X\right\},\] where $S_{n}\varphi_{\omega}:=\sum_{i=0}^{n-1}\varphi_{\theta^{i}\omega}\circ f_{\omega}^{i}$. Both quantities are measurable in $\omega$ \cite[Lemma 5.3]{bogen1}. The classical fiber topological pressure of $\varphi$ is given by 
\begin{equation}\label{ranpres}
    \pres(f,\varphi)=\lim_{\epsilon\to0}\limsup_{n\to\infty}\frac{1}{n}\int_{\Omega}\log Q_{n}(f,\omega,\varphi,\epsilon)\,\probinte=\lim_{\epsilon\to0}\limsup_{n\to\infty}\frac{1}{n}\int_{\Omega}\log P_{n}(f,\omega,\varphi,\epsilon)\,\probinte.
\end{equation}
In particular, $h_{\tp}(f):=\pres(f,0)$ is the fiber topological entropy. By \cite[Proposition 1.6]{kifer1}, for $\almost$,
\begin{equation}\label{randompres}
    \pres(f,\varphi)=\lim_{\epsilon\to0}\limsup_{n\to\infty}\frac{1}{n}\log Q_{n}(f,\omega,\varphi,\epsilon)=\lim_{\epsilon\to0}\limsup_{n\to\infty}\frac{1}{n}\log P_{n}(f,\omega,\varphi,\epsilon).
\end{equation}
The variational principle \cite[Theorem 6.1]{bogen1} states that
\begin{equation}\label{ranvp}
    \pres(f,\varphi)=\sup\left\{h_{\mu}(f)+\int_{ J}\varphi\,\dd\mu\colon\mu\in\M_{\prob}(f)\right\}.
\end{equation}
A measure attaining the supremum is an equilibrium state for $\varphi$.

Unless otherwise stated, we assume that $h_{\tp}(f)<\infty$ and that $\varphi\in L_{\prob}^{\infty}(\Omega,C(X))$. Set $M:=\supnorm{\varphi}$ for $\varphi\in L_{\prob}^{\infty}(\Omega,C(X))$ and $I:=[-M,M]$. Whenever countable generation is required, we work on a standard Borel model $(\Omega_{0},\F_{0},\prob_{0})$ of the base. Choose Borel versions of $\theta$ and its inverse that are mutual inverses on an invariant set of full measure. After modification on a null set, measurability of $\omega\mapsto f_{\omega}$ and $\omega\mapsto\varphi_{\omega}$ as maps into $C(X,X)$ and $C(X)$ follows by evaluation on a countable dense subset of $X$. We restrict to an invariant conull set $\Omega_{*}$ on which the Borel versions agree with the original maps at every iterate, the sections are continuous and $\supnorm{\varphi_{\omega}}\le M$.

\section{Nonlinear fiber topological pressure}\label{sec3}
\subsection{Definition}\label{sec3.1}
Following \cite{buzzi} and \cite{barreira}, we first define nonlinear fiber pressure using spanning and separated sets. For continuous $F:\R\to\R$ and $\omega\in\Omega_{*}$, put \[Q_{n}^{F}(f,\omega,\varphi,\epsilon):=\inf_{F_n}\sum_{x\in F_n}\exp\left(nF\left(\frac{S_{n}\varphi_{\omega}(x)}{n}\right)\right)\] and \[P_{n}^{F}(f,\omega,\varphi,\epsilon):=\sup_{E_n}\sum_{x\in E_n}\exp\left(nF\left(\frac{S_{n}\varphi_{\omega}(x)}{n}\right)\right)\] with the same conventions as in \secref{sec2}. Set both quantities equal to $1$ outside $\Omega_{*}$.
\begin{lemma}\label{measurable}
    Both $Q_{n}^{F}(f,\omega,\varphi,\epsilon)$ and $P_{n}^{F}(f,\omega,\varphi,\epsilon)$ are measurable.
\end{lemma}
\begin{proof}
    For $\mathbf{x}=(x_{1},\ldots,x_{k})\in X^{k}$, set $W_{n,k}(\omega,\mathbf{x}):=\sum_{i=1}^{k}\exp(nF(S_{n}\varphi_{\omega}(x_{i})/n))$ and \[s_{n,k}(\omega,\mathbf{x})=\min_{i\neq j}d_{n}^{\omega}(x_{i},x_{j}),\quad\quad r_{n,k}(\omega,\mathbf{x})=\sup_{y\in X}\min_{1\le i\le k}d_{n}^{\omega}(x_{i},y),\] where $s_{n,1}(\omega,\mathbf{x})=\infty$. All three functions are jointly measurable on $\Omega_{*}\times X^{k}$. For $r_{n,k}(\omega,\mathbf{x})$, we may take the supremum over a countable dense subset of $X$. On $\Omega_{*}$, for $a\in\R$, \[\{\omega\in\Omega_{*}\colon P_{n}^{F}(f,\omega,\varphi,\epsilon)>a\}=\bigcup_{k\ge1}\pi_{\Omega}\{(\omega,\mathbf{x})\in\Omega_{*}\times X^{k}\colon s_{n,k}(\omega,\mathbf{x})>\epsilon,W_{n,k}(\omega,\mathbf{x})>a\}\] and \[\{\omega\in\Omega_{*}\colon Q_{n}^{F}(f,\omega,\varphi,\epsilon)<a\}=\bigcup_{k\ge1}\pi_{\Omega}\{(\omega,\mathbf{x})\in\Omega_{*}\times X^{k}\colon r_{n,k}(\omega,\mathbf{x})\le\epsilon,W_{n,k}(\omega,\mathbf{x})<a\}.\] The measurable projection theorem \cite[Theorem III.23]{castaing} applies because the restricted base is complete. The constant extensions preserve measurability.
\end{proof}
For fixed $\epsilon>0$, choose a finite Borel partition of $X$ into $N_{\epsilon}$ sets of diameter less than $\epsilon$. Distinct points of a separated set have distinct length-$n$ itineraries, so its cardinality is at most $N_{\epsilon}^{n}$. Since maximal separated sets are spanning, almost surely \[\min_{I}F\le\frac{1}{n}\log Q_{n}^{F}(f,\omega,\varphi,\epsilon)\le\frac{1}{n}\log P_{n}^{F}(f,\omega,\varphi,\epsilon)\le\log N_{\epsilon}+\max_{I}F.\] Thus the logarithms are integrable. Monotonicity in the scale ensures that the following limit exists in $\R\cup\{\infty\}$.
\begin{definition}\label{nonranpres}
    Let $(X,f)$ be a random dynamical system, and let $\varphi\in L_{\prob}^{\infty}(\Omega,C(X))$. The \emph{nonlinear fiber topological pressure} of the potential $\varphi$ is defined by
    \[\pres_{F}(f,\varphi):=\lim_{\epsilon\to0}\limsup_{n\to\infty}\frac{1}{n}\int_{\Omega}\log Q_{n}^{F}(f,\omega,\varphi,\epsilon)\,\probinte.\]
\end{definition}
For $F=\id$ this is \eqref{ranpres}. Write $A_{n,\omega}(x):=S_{n}\varphi_{\omega}(x)/n$. To compare spanning and separated sets, define 
\begin{equation}\label{modulus}
    v_{\delta}(\varphi_{\omega}):=\sup\{|\varphi_{\omega}(x)-\varphi_{\omega}(y)|\colon x,y\in X,d(x,y)\le\delta\},
\end{equation} and $V_{n}(\omega,\delta):=n^{-1}\sum_{k=0}^{n-1}v_{\delta}(\varphi_{\theta^{k}\omega})$. A countable dense subset of $\{(x,y)\in X^{2}\colon d(x,y)\le\delta\}$ suffices to compute the supremum on $\Omega_{*}$. By the dominated convergence theorem and invariance of $\prob$ under $\theta$, $\lim_{\delta\to0}\sup_{n\ge1}\int_{\Omega}V_{n}(\omega,\delta)\,\probinte=\lim_{\delta\to0}\int_{\Omega}v_{\delta}(\varphi_{\omega})\,\probinte=0$. Write $C_{F}:=\supnorm{F|_{I}}$ and
\begin{equation}\label{modulusfunction}
    \rho_{F}(t):=\sup\left\{|F(a)-F(b)|\colon a,b\in I,|a-b|\le t\right\}.
\end{equation}
Whenever $d_{n}^{\omega}(x,y)\le\delta$, $|F(A_{n,\omega}(x))-F(A_{n,\omega}(y))|\le\rho_{F}(V_{n}(\omega,\delta))=:R_{n}(\omega,\delta)$. For any $r>0$, Markov's inequality gives \[\sup_{n\ge1}\int_{\Omega}R_{n}(\omega,\delta)\,\probinte\le\rho_{F}(r)+\frac{2C_{F}}{r}\int_{\Omega}v_{\delta}(\varphi_{\omega})\,\probinte.\] Letting $\delta\to0$ and then $r\to0$ yields
\begin{equation}\label{limit}
   \lim_{\delta\to0}\sup_{n\ge1}\int_{\Omega}R_{n}(\omega,\delta)\,\probinte=0. 
\end{equation}
Moreover, define $\overline{R}(\omega,\delta):=\limsup_{n\to\infty}R_{n}(\omega,\delta)$. Then, almost surely, we have
\begin{equation}\label{supremumlimit}
    \lim_{\delta\to0}\overline{R}(\omega,\delta)=0.
\end{equation} Indeed, for a sequence $\delta_{j}\to0$, the Birkhoff ergodic theorem gives \[\lim_{n\to\infty}V_{n}(\omega,\delta_{j})=\int_{\Omega}v_{\delta_{j}}(\varphi_{\omega})\,\probinte\] simultaneously for all $j\ge1$ on a conull set. The integrals tend to zero. Monotonicity in $\delta$ and continuity of $\rho_{F}$ at zero give \eqref{supremumlimit}.
\begin{proposition}\label{separated}
    \[\pres_{F}(f,\varphi)=\lim_{\epsilon\to0}\limsup_{n\to\infty}\frac{1}{n}\int_{\Omega}\log P_{n}^{F}(f,\omega,\varphi,\epsilon)\,\probinte.\]
\end{proposition}
\begin{proof}
    As in \cite[Theorem 4.3]{ma}, use $Q_{n}^{F}(f,\omega,\varphi,\epsilon)\le P_{n}^{F}(f,\omega,\varphi,\epsilon)$ for one direction. For the other, let $E$ be an $(\omega,n,\delta)$-separated set, and $G$ an $(\omega,n,\delta/2)$-spanning set. Choose $i(x)\in G$ with $d_{n}^{\omega}(x,i(x))\le\delta/2$ for $x\in E$. Separation makes $i$ injective. Since $|S_{n}\varphi_{\omega}(x)/n-S_{n}\varphi_{\omega}(i(x))/n|\le V_{n}(\omega,\delta/2)$, we have \[\bigg|F\left(\frac{S_{n}\varphi_{\omega}(x)}{n}\right)-F\left(\frac{S_{n}\varphi_{\omega}(i(x))}{n}\right)\bigg|\le R_{n}\left(\omega,\frac{\delta}{2}\right).\] Multiply by $n$, exponentiate, and sum over $x\in E$. We use the injectivity of $i$ to bound the corresponding sum over $G$ times $\exp(nR_{n}(\omega,\delta/2))$. Taking the supremum over $E$ and the infimum over $G$ gives the desired estimate. Integrate the normalized logarithms, take the limit superior in $n$ and let $\delta\to0$. The error vanishes by \eqref{limit}. The proof is complete.
\end{proof}
\subsection{Nonlinear variational principle}\label{sec3.2}
We say the random dynamical system $(X,f)$ with potential $\varphi\in L_{\prob}^{\infty}(\Omega,C(X))$, or simply the pair $(f,\varphi)$, has an \emph{abundance of ergodic measures} if for each $\mu\in\M_{\prob}(f)$, $h<h_{\mu}(f)$ and each $\epsilon>0$, there exists an ergodic measure $\nu\in\M_{\prob}^{e}(f)$ such that $h<h_{\nu}(f)$ and
\[\bigg|\int_{J}\varphi\,\dd\nu-\int_{J}\varphi\,\dd\mu\bigg|<\epsilon.\] The next theorem gives general bounds and two sufficient conditions for equality.
\begin{theorem}[Nonlinear variational principle]\label{vp}
    For every continuous $F\colon\R\to\R$, \[\sup_{\mu\in\M_{\prob}^{e}(f)}\left\{h_{\mu}(f)+F\left(\int_{ J}\varphi\,\dd\mu\right)\right\}\le\pres_{F}(f,\varphi)\le\sup_{\mu\in\M_{\prob}(f)}\left\{h_{\mu}(f)+F\left(\int_{ J}\varphi\,\dd\mu\right)\right\}.\] If in addition the pair $(f,\varphi)$ has an abundance of ergodic measures, or $F$ is convex, then equality holds.
\end{theorem}
We divide the proof into several lemmas. \lemref{step1} and \lemref{step2} give the two bounds. \lemref{step3} gives equality.
\begin{lemma}\label{step1}
    \[\sup_{\mu\in\M_{\prob}^{e}(f)}\left\{h_{\mu}(f)+F\left(\int_{ J}\varphi\,\dd\mu\right)\right\}\le\pres_{F}(f,\varphi).\]
\end{lemma}
\begin{proof}
    Fix $\mu\in\M_{\prob}^{e}(f)$. Note that $(J,\F\otimes\B,\mu,\Theta)$ is a measure-preserving dynamical system. The Birkhoff ergodic theorem and the Brin--Katok local entropy formula \cite[Theorem 2.1]{zhu2} give \[\lim_{n\to\infty}\frac{S_{n}\varphi_{\omega}(x)}{n}=\int_{J}\varphi\,\dd\mu,\quad\quad\lim_{\epsilon\to0}\liminf_{n\to\infty}-\frac{1}{n}\log\mu_{\omega}(B_{n}^{\omega}(x,\epsilon))=h_{\mu}(f)\] for $\mu$-a.e. $(\omega,x)\in J$. Given $r\in(0,1)$ and $h<h_{\mu}(f)$, choose $\epsilon>0$ small enough and $N$ large enough that for every $n\ge N$ the set \[A_{n}:=\left\{(\omega,x)\in J\colon\bigg|F\left(\frac{S_{n}\varphi_{\omega}(x)}{n}\right)-F\left(\int_{J}\varphi\,\dd\mu\right)\bigg|<r,\mu_{\omega}(B_{n}^{\omega}(x,2\epsilon))\le\e^{-nh}\right\}\] satisfies $\mu(A_n)>1-r^{2}$. The ball mass is jointly measurable by integration against the probability kernel $\mu_{\omega}$. Define $B_{n}=\{\omega\in\Omega_{*}\colon\mu_{\omega}(A_{n,\omega})>1-r\}$. Then $B_{n}$ satisfies $\prob(B_{n})>1-r$. For $\omega\in B_{n}$, choose a maximal $(\omega,n,\epsilon)$-separated set $E_{n,\omega}\subseteq A_{n,\omega}$. The balls of radius $2\epsilon$ centered at points of $E_{n,\omega}$ cover $A_{n,\omega}$, so \[1-r<\mu_{\omega}(A_{n,\omega})\le\sum_{x\in E_{n,\omega}}\mu_{\omega}(B_{n}^{\omega}(x,2\epsilon))\le\# E_{n,\omega}\exp(-nh).\]
    Thus we obtain \[\frac{1}{n}\log P_{n}^{F}(f,\omega,\varphi,\epsilon)\ge h+F\left(\int_{J}\varphi\,\dd\mu\right)-r+\frac{\log(1-r)}{n}\] on $B_{n}$. Outside $B_{n}$ the left-hand side is at least $\min_{I}F$. Integrating over $\Omega$ and using $\prob(B_{n}^{c})\le r$, we obtain
    \begin{equation*}
        \begin{aligned}
            \frac{1}{n}\int_{\Omega}\log P_{n}^{F}(f,\omega,\varphi,\epsilon)\,\probinte&\ge h+F\left(\int_{J}\varphi\,\dd\mu\right)-r+\frac{\log(1-r)}{n} \\
            &\quad -r\left|h+F\left(\int_{J}\varphi\,\dd\mu\right)-r-\min_{I}F\right|.
        \end{aligned}
    \end{equation*}
    Taking the limit inferior as $n\to\infty$ eliminates the fractional term. Then, letting $\epsilon\to0,r\to0$ and $h\to h_{\mu}(f)$ from below, we obtain $\pres_{F}(f,\varphi)\ge h_{\mu}(f)+F(\int_{J}\varphi\,\dd\mu)$ for any $\mu\in\M_{\prob}^{e}(f)$. The lemma is proved.
\end{proof}
\begin{lemma}\label{step2}
    \[\pres_{F}(f,\varphi)\le\sup_{\mu\in\M_{\prob}(f)}\left\{h_{\mu}(f)+F\left(\int_{ J}\varphi\,\dd\mu\right)\right\}.\]
\end{lemma}
\begin{proof}
    For convenience, write $A_{n,\omega}(x)=S_{n}\varphi_{\omega}(x)/n$ and \[S_{F}=\sup_{\mu\in\M_{\prob}(f)}\left\{h_{\mu}(f)+F\left(\int_{ J}\varphi\,\dd\mu\right)\right\}.\] Define \[K:=\overline{\left\{\left(\int_{J}\varphi\,\dd\mu,h_{\mu}(f)\right)\colon\mu\in\M_{\prob}(f)\right\}}\subset\R^{2}.\] Since the entropy map and the rotation map are affine, $K$ is convex. Moreover, $K$ is a closed subset of the compact rectangle $I\times[0,h_{\tp}(f)]$. Hence $K$ is compact. Let $H(\alpha):=\max\{b\colon(\alpha,b)\in K\}$ whenever $\alpha\in\pi_{1}(K)$ and $H(\alpha)=-\infty$ elsewhere. Then $H$ is upper semicontinuous and concave. Taking the closure preserves the suprema of the continuous functions $(\alpha,b)\mapsto b+q\alpha$ and $(\alpha,b)\mapsto b+F(\alpha)$. Consequently,
    \[\pres(f,q\varphi)=\sup_{\alpha\in\R}\{H(\alpha)+q\alpha\},\quad\quad S_{F}=\sup_{\alpha\in\R}\{H(\alpha)+F(\alpha)\}.\] By the Fenchel--Moreau theorem, $H(\alpha)=\inf_{q\in\R}\{\pres(f,q\varphi)-q\alpha\}$.

    Fix $r>0$. For any $a\in I$, there exists $q_{a}\in\R$ such that $\pres(f,q_{a}\varphi)-q_{a}a+F(a)<S_{F}+r$. Since the map $t\mapsto\pres(f,q_{a}\varphi)-q_{a}t+F(t)$ is continuous on $I$, the strict inequality persists in a neighborhood $U_{a}$ of $a$. The interval $I$ has a finite subcover $\bigcup_{i=1}^{L}U_{a_{i}}$. Let $q_{i}=q_{a_{i}}$. For any $t\in I$, there is $i\in\{1,\ldots,L\}$ such that $F(t)\le S_{F}+r-\pres(f,q_{i}\varphi)+q_{i}t$. Since $A_{n,\omega}(x)\in I$, \[\e^{nF(A_{n,\omega}(x))}\le\e^{n(S_{F}+r)}\sum_{i=1}^{L}\e^{-n\pres(f,q_{i}\varphi)}\e^{q_{i}S_{n}\varphi_{\omega}(x)}.\] Summing over any separated set $E$ and taking the supremum gives \[P_{n}^{F}(f,\omega,\varphi,\epsilon)\le\e^{n(S_{F}+r)}\sum_{i=1}^{L}\e^{-n\pres(f,q_{i}\varphi)}P_{n}(f,\omega,q_{i}\varphi,\epsilon).\] By \eqref{randompres} and monotonicity in the scale, for each $q_{i}$ and $\almost$, 
    \begin{equation}\label{estimation}
        \limsup_{n\to\infty}\frac{1}{n}\log P_{n}(f,\omega,q_{i}\varphi,\epsilon)\le\pres(f,q_{i}\varphi).
    \end{equation}
    On the intersection of these finitely many full-measure sets, we obtain
    \begin{equation*}
        \begin{aligned}
            \limsup_{n\to\infty}\frac{1}{n}\log P_{n}^{F}(f,\omega,\varphi,\epsilon)&\le S_{F}+r+\max_{1\le i\le L}\left\{\limsup_{n\to\infty}\frac{1}{n}\log P_{n}(f,\omega,q_{i}\varphi,\epsilon)-\pres(f,q_{i}\varphi)\right\} \\
            &\le S_{F}+r.
        \end{aligned}
    \end{equation*}
    For fixed $\epsilon>0$, the uniform upper bound $\log N_{\epsilon}+\max_{I}F$ from \secref{sec3.1} allows us to apply the reverse Fatou inequality. Hence \[\limsup_{n\to\infty}\frac{1}{n}\int_{\Omega}\log P_{n}^{F}(f,\omega,\varphi,\epsilon)\,\probinte\le\int_{\Omega}\limsup_{n\to\infty}\frac{1}{n}\log P_{n}^{F}(f,\omega,\varphi,\epsilon)\,\probinte\le S_{F}+r.\]
    Letting $\epsilon\to0$ and then $r\to0$ in \propref{separated} gives \[\pres_{F}(f,\varphi)\le\sup_{\mu\in\M_{\prob}(f)}\left\{h_{\mu}(f)+F\left(\int_{J}\varphi\,\dd\mu\right)\right\}.\]
\end{proof}
Apply the finite comparison in \lemref{step2} with $r=k^{-1}$ for $k\ge1$. Intersect the full-measure sets in \eqref{estimation} over all resulting slopes and scales $\epsilon=m^{-1}$ for $m\ge1$. Monotonicity in $\epsilon$ extends the bound to every positive scale. Letting $k\to\infty$ gives the following estimate.
\begin{corollary}\label{fiberwise}
    For $\almost$ and every $\epsilon>0$,
    \[\limsup_{n\to\infty}\frac{1}{n}\log P_{n}^{F}(f,\omega,\varphi,\epsilon)\le\sup_{\mu\in\M_{\prob}(f)}\left\{h_{\mu}(f)+F\left(\int_{J}\varphi\,\dd\mu\right)\right\}.\]
\end{corollary}
\begin{lemma}\label{step3}
    Suppose that either the pair $(f,\varphi)$ has an abundance of ergodic measures or $F$ is convex. Then \[\sup_{\mu\in\M_{\prob}(f)}\left\{h_{\mu}(f)+F\left(\int_{ J}\varphi\,\dd\mu\right)\right\}=\sup_{\mu\in\M_{\prob}^{e}(f)}\left\{h_{\mu}(f)+F\left(\int_{ J}\varphi\,\dd\mu\right)\right\}.\]
\end{lemma}
\begin{proof}
    One inequality follows immediately from $\M_{\prob}^{e}(f)\subseteq\M_{\prob}(f)$. It suffices to prove the opposite inequality under each of the two assumptions. Assume $(f,\varphi)$ has an abundance of ergodic measures. For each $\mu\in\M_{\prob}(f)$, $h<h_{\mu}(f)$, and $\epsilon>0$, there exists an ergodic measure $\nu\in\M_{\prob}^{e}(f)$ such that \[h_{\nu}(f)+F\left(\int_{J}\varphi\,\dd\nu\right)>h+F\left(\int_{J}\varphi\,\dd\mu\right)-\epsilon.\] Since $h$ and $\epsilon$ are arbitrary, this proves the reverse inequality.

    Now assume $F$ is convex. An invariant measure $\mu$ has an ergodic decomposition; see \appref{appendix}. \propref{decompose} and Jensen's inequality give
    \begin{equation*}
        \begin{aligned}
            h_{\mu}(f)+F\left(\int_{J}\varphi\,\dd\mu\right)&=\int_{\M_{\prob}^{e}(f)}h_{\nu}(f)\,\dd\tau_{\mu}(\nu)+F\left(\int_{\M_{\prob}^{e}(f)}\left(\int_{J}\varphi\,\dd\nu\right)\,\dd\tau_{\mu}(\nu)\right) \\
            &\le\int_{\M_{\prob}^{e}(f)}\left(h_{\nu}(f)+F\left(\int_{J}\varphi\,\dd\nu\right)\right)\,\dd\tau_{\mu}(\nu) \\
            &\le \sup_{\nu\in\M_{\prob}^{e}(f)}\left\{h_{\nu}(f)+F\left(\int_{J}\varphi\,\dd\nu\right)\right\}.
        \end{aligned}
    \end{equation*}
\end{proof}
\begin{proof}[Proof of \thmref{vp}]
    The inequalities follow from \lemref{step1} and \lemref{step2}, and the equality follows from \lemref{step3}.
\end{proof}

\section{Nonlinear equilibrium states}\label{sec4}
\subsection{Rotation set and entropy function}\label{sec4.1}
We retain the standard assumptions. The fiber topological entropy of the random dynamical system $(X,f)$ is finite, and so is the fiber pressure of any potential in $L_{\prob}^{\infty}(\Omega,C(X))$. For $q\in\R$ and $\varphi\in L_{\prob}^{\infty}(\Omega,C(X))$, define the classical fiber pressure function $\pres(q):=\pres(f,q\varphi)$. The \emph{rotation set} is defined by \[R_{\varphi}:=\left\{\int_{J}\varphi\,\dd\mu\colon\mu\in\M_{\prob}(f)\right\}.\] It is a nonempty compact interval since $\mu\mapsto\int_{J}\varphi\,\dd\mu$ is continuous and affine. Then set \[\underline{\alpha}:=\inf_{\mu\in\M_{\prob}(f)}\int_{J}\varphi\,\dd\mu,\quad\quad\overline{\alpha}:=\sup_{\mu\in\M_{\prob}(f)}\int_{J}\varphi\,\dd\mu.\] For $\alpha\in R_{\varphi}$, write \[\M(\alpha):=\left\{\mu\in\M_{\prob}(f)\colon\int_{J}\varphi\,\dd\mu=\alpha\right\}.\] The \emph{entropy functions} $\ent\colon R_{\varphi}\to\R\cup\{-\infty\}$ and $\ent_{e}\colon R_{\varphi}\to\R\cup\{-\infty\}$ are defined by \[\ent(\alpha):=\sup\{h_{\mu}(f)\colon\mu\in\M(\alpha)\},\quad\quad\ent_{e}(\alpha):=\sup\{h_{\mu}(f)\colon\mu\in\M(\alpha)\cap\M_{\prob}^{e}(f)\},\] with $\sup\varnothing=-\infty$.
\begin{proposition}\label{entropy}
    The following statements hold.

    (1) The function $\ent$ is finite and concave on $R_{\varphi}$.

    (2) For every $q\in\R$, \[\pres(q)=\sup_{\alpha\in R_{\varphi}}\{\ent(\alpha)+q\alpha\}.\]

    (3) If the entropy map $\mu\mapsto h_{\mu}(f)$ is upper semicontinuous, then so is $\ent$ and \[\ent(\alpha)=\inf_{q\in\R}\{\pres(q)-q\alpha\}.\]
\end{proposition}
\begin{proof}
    We have $0\le\ent(\alpha)\leq h_{\tp}(f)<\infty$. For $\mu_{1}\in\M(\alpha_{1})$, $\mu_{2}\in\M(\alpha_{2})$ and $t\in(0,1)$, the affinity of the entropy map gives \[\ent(t\alpha_{1}+(1-t)\alpha_{2})\ge h_{t\mu_{1}+(1-t)\mu_{2}}(f)=th_{\mu_{1}}(f)+(1-t)h_{\mu_{2}}(f).\] Taking the supremum independently over $\mu_{1}$ and $\mu_{2}$ proves concavity. Grouping measures in \eqref{ranvp} by their averages gives (2).

    Take $\alpha\in R_{\varphi}$. There exists $\mu\in\M_{\prob}(f)$ such that $\int_{J}\varphi\,\dd\mu=\alpha$. Then $\M(\alpha)\neq\varnothing$. The continuity of $\mu\mapsto\int_{J}\varphi\,\dd\mu$ implies that $\M(\alpha)$ is closed, hence compact. Therefore, by the upper semicontinuity of $\mu\mapsto h_{\mu}(f)$, there exists $\mu\in\M(\alpha)$ such that $\ent(\alpha)=h_{\mu}(f)$.

    Take a sequence $\{\alpha_{n}\}_{n\ge1}$ converging to $\alpha\in R_{\varphi}$. For each $n\ge1$, there exists $\mu_{n}\in\M(\alpha_{n})$ such that $h_{\mu_{n}}(f)=\ent(\alpha_{n})$. Passing first to a subsequence realizing $\limsup_{n\to\infty}\ent(\alpha_{n})$, and then to a further subsequence, we may assume that $\mu_{n}\to\mu$ in the weak$^*$ topology. Then we have $\int_{J}\varphi\,\dd\mu=\lim_{n\to\infty}\int_{J}\varphi\,\dd\mu_{n}=\lim_{n\to\infty}\alpha_{n}=\alpha$. Hence \[\limsup_{n\to\infty}\ent(\alpha_{n})=\limsup_{n\to\infty}h_{\mu_{n}}(f)\le h_{\mu}(f)\le\ent(\alpha),\] which proves upper semicontinuity.

    Extend the entropy function outside $R_{\varphi}$ by setting $\ent(\alpha)=-\infty$ for $\alpha\notin R_{\varphi}$. The extended $-\ent$ is a proper lower semicontinuous convex function. Since $\pres=(-\ent)^*$, the Fenchel--Moreau theorem gives $(-\ent)^{**}=-\ent$. Hence $\ent(\alpha)=\inf_{q\in\R}\{\pres(q)-q\alpha\}$ for $\alpha\in R_{\varphi}$.
\end{proof}
\begin{lemma}\label{differentiable}
    If $\mu_{q}$ is an equilibrium state for $q\varphi$, then $\int_{J}\varphi\,\dd\mu_{q}\in\partial\pres(q)$. In particular, $\pres'(q)=\int_{J}\varphi\,\dd\mu_{q}$ whenever $\pres$ is differentiable at $q$.
\end{lemma}
\begin{proof}
    For any $t\in\R$, \eqref{ranvp} gives $\pres(t)\ge h_{\mu_{q}}(f)+t\int_{J}\varphi\,\dd\mu_{q}=pres(q)+(t-q)\int_{J}\varphi\,\dd\mu_{q}$. Hence $\int_{J}\varphi\,\dd\mu_{q}$ is a subgradient of $\pres$ at $q$. If $\pres$ is differentiable at $q$, then $\partial\pres(q)=\{\pres'(q)\}$.
\end{proof}
\subsection{Ergodic approximation}
We now investigate the extent to which differentiability of the classical pressure function allows us to approximate prescribed rotation values and entropies by ergodic measures.
\begin{lemma}\label{ergodicderivative}
    Suppose that the entropy map is upper semicontinuous and $\pres$ is differentiable on $\R$. For $\alpha\in\introtation$, there exist $q(\alpha)\in\R$ and an ergodic equilibrium state $\mu_{\alpha}$ for $q(\alpha)\varphi$ such that \[\pres'(q(\alpha))=\int_{J}\varphi\,\dd\mu_{\alpha}=\alpha,\quad\quad h_{\mu_{\alpha}}(f)=\ent(\alpha).\]
\end{lemma}
\begin{proof}
    By \propref{entropy}(2), $\pres(q)-q\alpha\ge\max\{q(\underline{\alpha}-\alpha),q(\overline{\alpha}-\alpha)\}\to\infty$ as $|q|\to\infty$. Thus $\pres(q)-q\alpha$ attains its minimum at some $q(\alpha)\in\R$ with $\pres'(q(\alpha))=\alpha$. Compactness and upper semicontinuity give an equilibrium state for $q(\alpha)\varphi$. Almost every ergodic component is also an equilibrium state by \propref{decompose}. For any such component $\mu_{\alpha}$, \lemref{differentiable} gives $\int_{J}\varphi\,\dd\mu_{\alpha}=\alpha$, and $h_{\mu_{\alpha}}(f)=\pres(q(\alpha))-q(\alpha)\alpha=\ent(\alpha)$.
\end{proof}
To establish the abundance of ergodic measures, we may dispense with upper semicontinuity of the entropy map by considering ergodic measures with nearly maximal free energy. See also \cite[Lemma 4.7]{fenghuang} for a related approximation argument in the deterministic setting.
\begin{theorem}\label{aem}
    If $\pres$ is differentiable on $\R$, then the pair $(f,\varphi)$ has an abundance of ergodic measures.
\end{theorem}
\begin{proof}
    Let $\alpha\in\introtation$. By the proof of \lemref{ergodicderivative}, $\pres(q)-q\alpha\ge\max\{q(\underline{\alpha}-\alpha),q(\overline{\alpha}-\alpha)\}$. Hence $\lim_{|q|\to\infty}(\pres(q)-q\alpha)=\infty$ and there exists $q\in\R$ such that $\pres'(q)=\alpha$. Applying \thmref{vp} to the linear function $F_{q}(t)=qt$, we obtain a sequence of ergodic measures $\{\nu_{n}\}_{n\ge1}$ such that $\lim_{n\to\infty}(h_{\nu_{n}}(f)+q\int_{J}\varphi\,\dd\nu_{n})=\pres_{F_{q}}(f,\varphi)=\pres(q)$. Write $\alpha_{n}=\int_{J}\varphi\,\dd\nu_{n}$ and $\epsilon_{n}=\pres(q)-h_{\nu_{n}}(f)-q\alpha_{n}$. Then $\lim_{n\to\infty}\epsilon_{n}=0$. For any $t>0$, one has $\pres(q+t)\ge\pres(q)-\epsilon_{n}+t\alpha_{n}$. Hence \[\limsup_{n\to\infty}\alpha_{n}\le\frac{\pres(q+t)-\pres(q)}{t},\quad\quad\liminf_{n\to\infty}\alpha_{n}\ge\frac{\pres(q)-\pres(q-t)}{t}.\] Letting $t\to0+$ and using the differentiability of $\pres$, we have $\lim_{n\to\infty}\alpha_{n}=\pres'(q)=\alpha$. As a consequence, $\lim_{n\to\infty}h_{\nu_{n}}(f)=\pres(q)-q\alpha\ge\ent(\alpha)$. Therefore, for any invariant measure $\mu\in\M_{\prob}(f)$ with $\int_{J}\varphi\,\dd\mu=\alpha$, $\lim_{n\to\infty}h_{\nu_{n}}(f)\ge\ent(\alpha)\ge h_{\mu}(f)$. This establishes the abundance of ergodic measures.

    If $\alpha$ is an endpoint of a nondegenerate interval, choose a measure $\nu$ with an interior average. Let $\mu_{t}=(1-t)\mu+t\nu$. By affinity of the entropy map and linearity of integration, we have $\lim_{t\to0}h_{\mu_{t}}(f)=h_{\mu}(f)$ and $\lim_{t\to0}\int_{J}\varphi\,\dd\mu_{t}=\int_{J}\varphi\,\dd\mu$. Choose $t>0$ so that the average changes by less than $\epsilon/2$ and $h_{\mu}(f)>h$. Apply the interior case to $\mu_{t}$ and the result follows.

    If $R_{\varphi}$ is a singleton, all averages coincide. By the classical variational principle over ergodic measures (see, for instance, the discussion following \cite[Theorem 3.1]{liu}), $h_{\tp}(f)=\sup_{\nu\in\M_{\prob}^{e}(f)}h_{\nu}(f)$. Hence the abundance of ergodic measures follows immediately.
\end{proof}
\subsection{Existence and characterization of nonlinear equilibrium states}\label{sec4.2}
Throughout this subsection, we assume that the nonlinear variational principle holds. We first express nonlinear fiber pressure as an optimization problem on the interval. This formulation provides a convenient description of nonlinear equilibrium states.
\begin{proposition}\label{nonlinearspectrum}
    \[\pres_{F}(f,\varphi)=\sup_{\alpha\in R_{\varphi}}\{\ent(\alpha)+F(\alpha)\}.\]
\end{proposition}
\begin{proof}
    Group the measures in the nonlinear variational principle by $\alpha=\int_{J}\varphi\,\dd\mu$. The supremum on each set $\M(\alpha)$ is $\ent(\alpha)+F(\alpha)$, which proves the formula.
\end{proof}
A measure $\mu\in\M_{\prob}(f)$ is said to be a \emph{nonlinear equilibrium state} for $(F,\varphi)$ if \[\pres_{F}(f,\varphi)=h_{\mu}(f)+F\left(\int_{J}\varphi\,\dd\mu\right).\] Denote the set of all nonlinear equilibrium states by $\E_{F}(\varphi)$.
\begin{proposition}[Existence of nonlinear equilibrium states]\label{existence}
    If the entropy map is upper semicontinuous, a nonlinear equilibrium state exists. If $F$ is also convex, there is an ergodic nonlinear equilibrium state.
\end{proposition}
\begin{proof}
    The map $\mu\mapsto h_{\mu}(f)+F(\int_{J}\varphi\,\dd\mu)$ is upper semicontinuous, so it attains the supremum on the compact set $\M_{\prob}(f)$. Hence there exists a nonlinear equilibrium state for $(F,\varphi)$. For convex $F$, the inequalities in the proof of \lemref{step3} are equalities at a maximizer. Thus almost every ergodic component is also a maximizer.
\end{proof}
Define the function $\F_{F}(\alpha):=\ent(\alpha)+F(\alpha)$ on $R_{\varphi}$ and consider the rotation set restricted to the subset of nonlinear equilibrium states for $(F,\varphi)$, that is, \[E_{\varphi}:=\left\{\int_{J}\varphi\,\dd\mu\colon\mu\in\E_{F}(\varphi)\right\}.\]
\begin{proposition}[Characterization of nonlinear equilibrium states]\label{characterization}
    If the entropy map is upper semicontinuous, then $E_{\varphi}$ is the nonempty compact set of maximizers of $\F_{F}$ on $R_{\varphi}$, and \[\E_{F}(\varphi)=\bigcup_{\alpha\in E_{\varphi}}\{\mu\in\M(\alpha)\colon h_{\mu}(f)=\ent(\alpha)\}.\]
\end{proposition}
\begin{proof}
    By \propref{entropy}(3), $\F_{F}$ is upper semicontinuous on the compact interval $R_{\varphi}$. Its set of maximizers is therefore nonempty and compact. For every $\mu\in\M_{\prob}(f)$ with $\int_{J}\varphi\,\dd\mu=\alpha$, \propref{nonlinearspectrum} gives \[h_{\mu}(f)+F(\alpha)\le \F_{F}(\alpha)\le\sup_{\alpha\in R_{\varphi}}\F_{F}(\alpha)=\pres_{F}(f,\varphi).\] Equality holds exactly when $\alpha$ maximizes $\F_{F}$ and $h_{\mu}(f)=\ent(\alpha)$. Since $\M(\alpha)$ is compact and the entropy map is upper semicontinuous, each maximizing $\alpha$ admits such a measure. Hence $E_{\varphi}$ consists of maximizers of $\F_{F}$. Then the description of $\E_{F}(\varphi)$ follows.
\end{proof}
\begin{theorem}\label{equilibriumstate}
    Let $F\in C^{1}(\R)$ and $\mu\in\M_{\prob}(f)$ with $\int_{J}\varphi\,\dd\mu=\alpha$. Then the following statements hold.

    (1) If $\mu$ is a nonlinear equilibrium state for $(F,\varphi)$, then it is a classical equilibrium state for $F'(\alpha)\varphi$.

    (2) If $F$ is concave on $R_{\varphi}$, then the converse holds.

    (3) If $\pres$ is differentiable at $F'(\alpha)$, every nonlinear equilibrium state $\mu$ with $\int_{J}\varphi\,\dd\mu=\alpha$ satisfies the self-consistent equation $\pres'(F'(\alpha))=\alpha$.
\end{theorem}
\begin{proof}
    (1) For any $\nu\in\M_{\prob}(f)$ and $t\in[0,1]$, consider the convex combination $(1-t)\mu+t\nu$ of $\mu$ and $\nu$. Define the function \[G(t):=h_{(1-t)\mu+t\nu}(f)+F\left(\int_{J}\varphi\,\dd((1-t)\mu+t\nu)\right).\] Since the entropy map is affine, we have $G(t)=(1-t)h_{\mu}(f)+th_{\nu}(f)+F((1-t)\int_{J}\varphi\,\dd\mu+t\int_{J}\varphi\,\dd\nu)$. Since $G(t)$ attains its supremum at $t=0$, its right derivative satisfies \[\lim_{t\to0+}\frac{G(t)-G(0)}{t}=G_{+}'(0)=h_{\nu}(f)-h_{\mu}(f)+F'(\alpha)\left(\int_{J}\varphi\,\dd\nu-\alpha\right)\le0.\] The classical variational principle gives (1). Conversely, if $\mu$ is an equilibrium state for $F'(\alpha)\varphi$ and $F$ is concave on $R_{\varphi}$, then
    \begin{equation*}
        \begin{aligned}
            h_{\nu}(f)+F\left(\int_{J}\varphi\,\dd\nu\right)&\le h_{\nu}(f)+F(\alpha)+\int_{J}F'(\alpha)\varphi\,\dd\nu-F'(\alpha)\alpha \\
            &\le h_{\mu}(f)+F(\alpha)
        \end{aligned}
    \end{equation*} for every $\nu\in\M_{\prob}(f)$. This proves (2). Part (3) follows from (1) and \lemref{differentiable}.
\end{proof}
\subsection{Equilibrium states for regular pairs}\label{sec4.3}
We next impose additional regularity assumptions under which nonlinear equilibrium states can be described explicitly in terms of classical equilibrium states. In particular, we obtain uniqueness when the nonlinearity is concave on the rotation interval. Following \cite[Definition 3.8]{buzzi}, a concave function $g\colon\R\to\R\cup\{-\infty\}$ is said to be \emph{concave of $C^{1}$-Legendre type} if it is upper semicontinuous on $\R$, its domain has nonempty interior $\inter(\dom(g))$, it is strictly concave and $C^{1}$ smooth on that interior, and $\lim_{n\to\infty}|g'(x_{n})|=\infty$ for all sequences $\{x_{n}\}_{n\ge1}$ with $x_{n}\in\inter(\dom(g))$ that converge to a boundary point of $\dom(g)$.

A function $g\colon\R\to\R\cup\{\infty\}$ is \emph{convex of $C^{1}$-Legendre type} if $-g$ is concave of $C^{1}$-Legendre type. By \cite[Theorem 26.5]{rockafellar}, the Legendre transform of any concave function $g$ of $C^{1}$-Legendre type is the convex function $(-g)^{*}$ of $C^{1}$-Legendre type.

\begin{definition}\label{legendresystem}
    The pair $(f,\varphi)$ is \emph{$C^{1}$-Legendre} if $R_{\varphi}$ has nonempty interior, $h_{\tp}(f)<\infty$, and $\ent$ extended by $-\infty$ outside $R_{\varphi}$ is concave of $C^{1}$-Legendre type. It is \emph{$C^{1}$-regular} if, in addition, every potential in $\spa\{\varphi,\ind\}$ has a unique equilibrium state. 
\end{definition}
For deterministic examples, see \cite[Section 1.5]{buzzi} and \cite[Section 4.2]{barreira}. For a $C^{1}$-Legendre pair $(f,\varphi)$, $\ent$ is continuous on $R_{\varphi}$ and $C^{1}$ on its interior $\introtation$. Indeed, continuity at the endpoints follows from concavity and upper semicontinuity. For instance, fix $\alpha\in\introtation$. We have \[\ent((1-t)\underline{\alpha}+t\alpha)\ge(1-t)\ent(\underline{\alpha})+t\ent(\alpha).\] Letting $t\to0+$ and using upper semicontinuity gives continuity at $\underline{\alpha}$. The other endpoint is treated similarly. By \propref{entropy}(2) and Legendre duality, $\pres=(-h)^{*}$ is $C^{1}$ smooth and strictly convex on $\R$, and $\pres'$ maps $\R$ bijectively onto $\introtation$. For each $\alpha\in\introtation$, there is a unique $q(\alpha):=(\pres')^{-1}(\alpha)=-\ent'(\alpha)\in\R$ such that $\ent(\alpha)=\pres(q(\alpha))-q(\alpha)\alpha$. \thmref{aem} implies that every $C^{1}$-Legendre pair has an abundance of ergodic measures, so \thmref{vp} applies to every continuous $F\colon\R\to\R$. We now characterize nonlinear equilibrium states under the additional assumption of $C^{1}$-regularity.
\begin{proposition}\label{regularity}
    Suppose that $(f,\varphi)$ is $C^{1}$-regular. For $\alpha\in\introtation$, there is a unique measure $\mu_{q(\alpha)}\in\M(\alpha)$ satisfying \[h_{\mu_{q(\alpha)}}(f)=\ent(\alpha)=\pres(q(\alpha))-q(\alpha)\alpha.\] It is the unique ergodic classical equilibrium state for $q(\alpha)\varphi$.
\end{proposition}
\begin{proof}
    Let $\alpha\in\introtation$. Since $(f,\varphi)$ is $C^{1}$-regular, there exists a unique $q(\alpha)\in\R$ such that $\pres'(q(\alpha))=\alpha$. By \lemref{differentiable}, the unique equilibrium state $\mu_{q(\alpha)}$ has average $\int_{J}\varphi\,\dd\mu_{q(\alpha)}=\alpha$. Its entropy is $h_{\mu_{q(\alpha)}}(f)=\pres(q(\alpha))-q(\alpha)\int_{J}\varphi\,\dd\mu_{q(\alpha)}=\ent(\alpha)$. Conversely, if $\nu\in\M(\alpha)$ satisfies $h_{\nu}(f)=\ent(\alpha)$, then $h_{\nu}(f)+q(\alpha)\int_{J}\varphi\,\dd\nu=\ent(\alpha)+q(\alpha)\alpha=\pres(q(\alpha))$. Hence $\nu$ is an equilibrium state for $q(\alpha)\varphi$ and equals $\mu_{q(\alpha)}$. By \propref{decompose}, almost every ergodic component is also an equilibrium state. Uniqueness therefore implies ergodicity.
\end{proof}
\begin{theorem}[Nonlinear equilibrium states for $C^{1}$-regular pairs]\label{C1regular}
    Suppose that $(f,\varphi)$ is $C^{1}$-regular and $F\in C^{1}(\R)$. Then the following statements hold.

    (1) The set $E_{\varphi}$ coincides with the set of maximizers of $\F_{F}$ and is a nonempty compact subset of $\introtation$, and $\E_{F}(\varphi)=\{\mu_{q(\alpha)}\colon\alpha\in E_{\varphi}\}$, where $\mu_{q(\alpha)}$ is the unique ergodic classical equilibrium state for $q(\alpha)\varphi$.

    (2) For $\alpha\in E_{\varphi}$, $q(\alpha)=F'(\alpha)$ and $\pres'(F'(\alpha))=\alpha$.

    (3) If $F$ is concave on $R_{\varphi}$, then there is a unique nonlinear equilibrium state for $(F,\varphi)$. It is $\mu_{q(\alpha_{*})}$, where $\alpha_{*}$ is the unique maximizer of $\F_{F}$.
\end{theorem}
\begin{proof}
    By \thmref{aem} and \propref{nonlinearspectrum}, $\pres_{F}(f,\varphi)=\sup_{\alpha\in R_{\varphi}}\F_{F}(\alpha)$, where $\F_{F}=\ent+F$ is continuous. The derivative $\ent'$ tends to $\infty$ at the left endpoint and to $-\infty$ at the right endpoint. Since $F'$ is bounded on $R_{\varphi}$, $\F_{F}$ is increasing near the left endpoint and decreasing near the right one. Its maximizers therefore form a nonempty compact subset of the interior.

    Let $\alpha$ be a maximizer of $\F_{F}$. \propref{regularity} gives the unique ergodic measure $\mu_{q(\alpha)}\in\M(\alpha)$ such that $h_{\mu_{q(\alpha)}}(f)=\ent(\alpha)$. It follows that $\pres_{F}(f,\varphi)=\ent(\alpha)+F(\alpha)=h_{\mu_{q(\alpha)}}(f)+F(\int_{J}\varphi\,\dd\mu_{q(\alpha)})$. Hence $\mu_{q(\alpha)}$ is a nonlinear equilibrium state and $\alpha\in E_{\varphi}$. Conversely, suppose that $\mu\in\E_{F}(\varphi)$. Write $\alpha=\int_{J}\varphi\,\dd\mu$. Then \[\pres_{F}(f,\varphi)=h_{\mu}(f)+F(\alpha)\le\ent(\alpha)+F(\alpha)\le\pres_{F}(f,\varphi).\] Therefore, $\alpha$ is a maximizer of $\F_{F}$ and $h_{\mu}(f)=\ent(\alpha)$. By \propref{regularity}, we obtain $\mu=\mu_{q(\alpha)}$, which proves (1).

    At a maximizing level, $\F_{F}'(\alpha)=\ent'(\alpha)+F'(\alpha)=0$, which gives (2). If $F$ is concave, $\F_{F}$ is strictly concave on the interior, so (3) follows from (1) and \propref{regularity}.
\end{proof}

\section{Nonlinear fiber Bowen pressure and entropy spectra}\label{sec5}
\subsection{Nonlinear fiber Bowen pressure}\label{sec5.1}
Following \cite{bowen,pesin}, fix a finite open cover $\U$ of $X$. Let $\calis_{n}(\U):=\{(U_{1},\ldots,U_{n})\colon U_{j}\in\U,\ 1\le j\leq n\}$. For $\bfU=(U_{1},\ldots,U_{n})\in\calis_{n}(\U)$, set $\ell(\bfU)=n$. For $\omega\in\Omega$, we define the cylinder \[X_{\omega}(\bfU):=\{x\in X\colon f_{\omega}^{k-1}(x)\in U_{k},k=1,\ldots,\ell(\bfU)\}.\] For each $\bfU\in\calis_{n}(\U)$, let \[\varphi_{F}(\omega,\bfU):=\sup_{x\in X_{\omega}(\bfU)}nF\left(\frac{S_{n}\varphi_{\omega}(x)}{n}\right)\] if $X_{\omega}(\bfU)\neq\varnothing$ and $-\infty$ if $X_{\omega}(\bfU)=\varnothing$. For any subset $Z\subseteq X$ and $s\in\R$, put \[M_{Z}^{F}(s,\omega,\varphi,\U):=\lim_{n\to\infty}\inf_{\Gamma}\sum_{\bfU\in\Gamma}\exp(-s\ell(\bfU)+\varphi_{F}(\omega,\bfU))\] with the infimum taken over all $\Gamma\subseteq\bigcup_{k\ge n}\calis_{k}(\U)$ whose cylinders cover $Z$. The infimum is nondecreasing in $n$. For nonempty $Z$ and $\omega\in\Omega_{*}$, the map $s\mapsto M_{Z}^{F}(s,\omega,\varphi,\U)$ has a unique critical value lying between $\min_{I}F$ and $\log\#\U+\max_{I}F$. Define \[\pres_{F}(Z,\omega,\varphi,\U):=\inf\{s\in\R\colon M_{Z}^{F}(s,\omega,\varphi,\U)=0\}\] and $\pres_{F}(\varnothing,\omega,\varphi,\U)=-\infty$.
\begin{lemma}\label{diameter}
    For $\almost$ and every subset $Z\subseteq X$, the limit \[\pres_{F}(Z,\omega,\varphi)=\lim_{\diam\U\to0}\pres_{F}(Z,\omega,\varphi,\U)\] exists.
\end{lemma}
\begin{proof}
    Fix $\omega\in\Omega_{*}$ satisfying \eqref{supremumlimit}. Let $\V$ be a finite open cover of $X$ with diameter smaller than the Lebesgue number of $\U$. Then each element $V_{i}\in\V$ is contained in some set $U(V_{i})\in\U$. Write $\bfU(\bfV)=(U(V_{1}),\ldots,U(V_{n}))$ for each $\bfV=(V_{1},\ldots,V_{n})\in\calis_{n}(\V)$. If $\Gamma\subseteq\bigcup_{k\ge n}\calis_{k}(\V)$ covers $Z$, then the collection \[\{\bfU(\bfV)\colon \bfV\in\Gamma\}\subseteq\bigcup_{k\ge n}\calis_{k}(\U)\] also covers $Z$. Without loss of generality, assume that every cylinder in the covering family intersects $Z$. Since $d_{n}^{\omega}(x,y)\le\diam\U$ for any $x,y\in X_{\omega}(\bfU)$, it follows from \eqref{modulus} and \eqref{modulusfunction} that \[F\left(\frac{S_{n}\varphi_{\omega}(x)}{n}\right)\le F\left(\frac{S_{n}\varphi_{\omega}(y)}{n}\right)+R_{n}(\omega,\diam\U).\] Furthermore, $\lim_{\diam\U\to0}\overline{R}(\omega,\diam\U)=0$ by \eqref{supremumlimit}. Given $r>0$, there exists $N\ge1$ such that for all $n\ge N$, $R_{n}(\omega,\diam\U)\le\overline{R}(\omega,\diam\U)+r$. Hence, \[\varphi_{F}(\omega,\bfU(\bfV))\le \varphi_{F}(\omega,\bfV)+n(\overline{R}(\omega,\diam\U)+r)\] for each $\bfV\in\Gamma$ with $\ell(\bfV)=n\ge N$. Then \[M_{Z}^{F}(s,\omega,\varphi,\U)\le M_{Z}^{F}(s-\overline{R}(\omega,\diam\U)-r,\omega,\varphi,\V).\] Therefore, \[\pres_{F}(Z,\omega,\varphi,\U)-\overline{R}(\omega,\diam\U)-r\le\liminf_{\diam\V\to0}\pres_{F}(Z,\omega,\varphi,\V).\] Letting $r\to0$ and $\diam\U\to0$, we have \[\limsup_{\diam\U\to0}\pres_{F}(Z,\omega,\varphi,\U)\le\liminf_{\diam\V\to0}\pres_{F}(Z,\omega,\varphi,\V),\] which establishes the limit of $\pres_{F}(Z,\omega,\varphi,\U)$ as $\diam\U\to0$.
\end{proof}
We call the limit $\pres_{F}(Z,\omega,\varphi)$ the \emph{nonlinear fiber Bowen pressure} of $\varphi$ on $Z$ in the fiber over $\omega$, with the convention $\pres_{F}(\varnothing,\omega,\varphi)=-\infty$.
\begin{lemma}\label{countability}
    For $\almost$, the following properties hold for all subsets $Z,Z_{i}$ of $X$.

    (1) If $Z_{1}\subseteq Z_{2}$, then $\pres_{F}(Z_{1},\omega,\varphi)\le\pres_{F}(Z_{2},\omega,\varphi)$.

    (2) $\pres_{F}(\bigcup_{i\ge1}Z_{i},\omega,\varphi)=\sup_{i\ge1}\pres_{F}(Z_{i},\omega,\varphi)$.

    (3) If $F\le G$, then $\pres_{F}(Z,\omega,\varphi)\le\pres_{G}(Z,\omega,\varphi)$.
\end{lemma}
\begin{proof}
    Properties (1) and (3) are obvious. We show property (2). Let $\U$ be a fixed finite open cover of $X$, and let $Z=\bigcup_{i\ge1}Z_{i}$. By monotonicity, it is clear that $\pres_{F}(Z,\omega,\varphi,\U)\ge\sup_{i\ge1}\pres_{F}(Z_{i},\omega,\varphi,\U)$. Take $s>\sup_{i\ge1}\pres_{F}(Z_{i},\omega,\varphi,\U)$. Then $M_{Z_{i}}^{F}(s,\omega,\varphi,\U)=0$ for each $i\ge1$. Hence, for every $N\ge1$ and $\epsilon>0$, there exists a collection $\Gamma_{i}$ of strings of length at least $N$ whose cylinders cover $Z_{i}$ such that \[\sum_{\bfU\in\Gamma_{i}}\exp(-s\ell(\bfU)+\varphi_{F}(\omega,\bfU))\le\frac{\epsilon}{2^{i}}.\] Let $\Gamma=\bigcup_{i=1}^{\infty}\Gamma_{i}$. Then $\Gamma$ covers $Z$ and \[\inf_{\Gamma}\sum_{\bfU\in\Gamma}\exp(-s\ell(\bfU)+\varphi_{F}(\omega,\bfU))\le\sum_{i=1}^{\infty}\sum_{\bfU\in\Gamma_{i}}\exp(-s\ell(\bfU)+\varphi_{F}(\omega,\bfU))\le\sum_{i=1}^{\infty}\frac{\epsilon}{2^{i}}=\epsilon.\] Hence $\inf_{\Gamma}\sum_{\bfU\in\Gamma}\exp(-s\ell(\bfU)+\varphi_{F}(\omega,\bfU))=0$. Letting $N\to\infty$ gives $M_{Z}^{F}(s,\omega,\varphi,\U)=0$. So $\pres_{F}(Z,\omega,\varphi,\U)\le s$. Since $s$ is arbitrary, we have $\pres_{F}(\bigcup_{i\ge1}Z_{i},\omega,\varphi,\U)=\sup_{i\ge1}\pres_{F}(Z_{i},\omega,\varphi,\U)$. By the estimate in \lemref{diameter}, $\pres_{F}(\bigcup_{i\ge1}Z_{i},\omega,\varphi,\U)\le\sup_{i\ge1}\pres_{F}(Z_{i},\omega,\varphi)+\overline{R}(\omega,\diam\U)$ for any $\U$. Letting $\diam\U\to0$ gives $\pres_{F}(\bigcup_{i\ge1}Z_{i},\omega,\varphi)\le\sup_{i\geq1}\pres_{F}(Z_{i},\omega,\varphi)$.
\end{proof}
Write $\varphi(\omega,\bfU)=\varphi_{\id}(\omega,\bfU)$ and $\pres(Z,\omega,\varphi):=\pres_{\id}(Z,\omega,\varphi)$. The \emph{fiber Bowen entropy} of $Z$ is $h(f|Z,\omega)=\pres_{0}(Z,\omega,\varphi)=\pres(Z,\omega,0)$. The following lemma is useful.
\begin{lemma}\label{principle}
    For each $\mu\in\M_{\prob}^{e}(f)$ and $\almost$, every Borel subset $Z\subseteq X$ with $\mu_{\omega}(Z)>0$ satisfies \[\pres_{F}(Z,\omega,\varphi)\ge h_{\mu}(f)+F\left(\int_{J}\varphi\,\dd\mu\right).\]
\end{lemma}
\begin{proof}
    Write $A_{n,\omega}(x)=S_{n}\varphi_{\omega}(x)/n$, $h=h_{\mu}(f)<\infty$ and $\mu(\varphi)=\int_{J}\varphi\,\dd\mu$. There is a measurable subset $\Omega_{\mu}\subseteq\Omega$ with $\prob(\Omega_{\mu})=1$ such that \lemref{diameter} applies, and \[\lim_{n\to\infty}A_{n,\omega}(x)=\mu(\varphi),\quad\quad\lim_{\epsilon\to0}\liminf_{n\to\infty}-\frac{1}{n}\log\mu_{\omega}(B_{n}^{\omega}(x,\epsilon))=h\] hold for each $\omega\in\Omega_{\mu}$ and $\mu_{\omega}$-a.e. $x\in X$. Fix $\omega\in\Omega_{\mu}$ and take an arbitrary Borel set $Z\subseteq X$ with $\mu_{\omega}(Z)>0$. Taking radii $m^{-1}$ and integer thresholds $N_{0}$, we obtain a countable family of sets on which both estimates hold for all $n\ge N_{0}$. Their union has full conditional measure in $Z$, so one of them has positive conditional measure. Suppose $\mu_{\omega}(Z')>0$ for some $Z'\subseteq Z$. For all $x\in Z'$ and $n\ge N_{0}$, $F(A_{n,\omega}(x))\ge F(\mu(\varphi))-r$ and $\mu_{\omega}(B_{n}^{\omega}(x,\epsilon))\le\exp(-n(h-r))$. Take a finite open cover $\U$ of $X$ with $\diam\U<\epsilon$. Fix $N\ge N_{0}$. Let $\Gamma$ be an admissible family covering $Z'$ such that every cylinder meets $Z'$ and every string has length at least $N$. For each $\bfU\in\Gamma$, set $n=\ell(\bfU)$ and choose $x_{\bfU}\in X_{\omega}(\bfU)\cap Z'$. Then $X_{\omega}(\bfU)\subseteq B_{n}^{\omega}(x_{\bfU},\epsilon)$. We have \[\varphi_{F}(\omega,\bfU)\ge nF(A_{n,\omega}(x_{\bfU}))\ge n(F(\mu(\varphi))-r),\] while $\mu_{\omega}(X_{\omega}(\bfU))\le\exp(-n(h-r))$. Fix $s<h+F(\mu(\varphi))-2r$ and set $c=h+F(\mu(\varphi))-2r-s>0$. We have
    \begin{equation*}
        \begin{aligned}
            \e^{-sn+\varphi_{F}(\omega,\bfU)}&\ge\e^{n(F(\mu(\varphi))-r-s)} \\
            &=\e^{n(h+F(\mu(\varphi))-2r-s)}\e^{-n(h-r)} \\
            &\ge\e^{nc}\mu_{\omega}(X_{\omega}(\bfU)\cap Z').
        \end{aligned}
    \end{equation*} For admissible $\Gamma$ covering $Z'$, $\sum_{\bfU\in\Gamma}\exp(-s\ell(\bfU)+\varphi_{F}(\omega,\bfU))\ge\e^{Nc}\mu_{\omega}(Z')$. Letting $N\to\infty$ gives $M_{Z'}^{F}(s,\omega,\varphi,\U)=\infty$. Hence \[\pres_{F}(Z,\omega,\varphi,\U)\ge\pres_{F}(Z',\omega,\varphi,\U)\ge h+F(\mu(\varphi))-2r.\] The lemma follows by letting $\diam\U\to0$ and $r\to0$.
\end{proof}
The nonlinear fiber Bowen pressure of $\varphi$ on the entire space $X$ almost surely recovers the nonlinear fiber topological pressure in \defref{nonranpres} when $(f,\varphi)$ has an abundance of ergodic measures or $F$ is convex.
\begin{proposition}\label{identity}
    Suppose that either the pair $(f,\varphi)$ has an abundance of ergodic measures or $F$ is convex. Then $\pres_{F}(X,\omega,\varphi)=\pres_{F}(f,\varphi)$ for $\almost$.
\end{proposition}
\begin{proof}
    By \corref{fiberwise} and \thmref{vp}, we have \[\limsup_{n\to\infty}\frac{1}{n}\log P_{n}^{F}(f,\omega,\varphi,\epsilon)\le\pres_{F}(f,\varphi)\] for all $\epsilon>0$ on a single set of full measure. Fix $\omega$ for which the preceding estimate, \eqref{supremumlimit} and \lemref{diameter} hold. Let $\U$ be a finite open cover of $X$ with Lebesgue number $\eta$. Take $0<\epsilon<\eta/2$. Let $E_{n}$ be a maximal $(\omega,n,\epsilon)$-separated set of $X$. For each $x\in E_{n}$ and $0\le i\leq n-1$, choose $U_{x,i}\in\U$ such that $\overline{B}(f_{\omega}^{i}(x),\epsilon)\subseteq U_{x,i}$. Let $\bfU_{x}=(U_{x,0},\ldots,U_{x,n-1})$. Then $\{y\colon d_{n}^{\omega}(x,y)\le\epsilon\}\subseteq X_{\omega}(\bfU_{x})$ and hence $X\subseteq\bigcup_{x\in E_{n}}X_{\omega}(\bfU_{x})$. As a consequence, \[\sum_{x\in E_{n}}\e^{-sn+\varphi_{F}(\omega,\bfU_{x})}\le\e^{-sn+nR_{n}(\omega,\delta)}P_{n}^{F}(f,\omega,\varphi,\epsilon),\] where $\delta=\diam\U$. Hence $\pres_{F}(X,\omega,\varphi,\U)\le\pres_{F}(f,\varphi)+\overline{R}(\omega,\delta)$. Letting $\delta\to0$ gives the upper bound. We next prove the lower bound. Choose ergodic $\mu_{j}$ with \[\lim_{j\to\infty}\left(h_{\mu_{j}}(f)+F\left(\int_{J}\varphi\,\dd\mu_{j}\right)\right)=\pres_{F}(f,\varphi)\] by \thmref{vp}. Apply \lemref{principle} with $Z=X$ and intersect the full-measure sets over $j\ge1$. The equality follows.
\end{proof}
\begin{corollary}\label{corollary}
    The following holds almost surely.

    (1) $\pres(X,\omega,\varphi)=\pres(f,\varphi)$.

    (2) $h(f|X,\omega)=h_{\tp}(f)$.
\end{corollary}

\subsection{Birkhoff level sets}\label{sec5.2}
For $\alpha\in\R$, define the level set of the Birkhoff average by \[B(\alpha):=\left\{(\omega,x)\in J\colon\lim_{n\to\infty}\frac{S_{n}\varphi_{\omega}(x)}{n}=\alpha\right\}\] and its $\omega$-section \[B_{\omega}(\alpha):=\{x\in X\colon(\omega,x)\in B(\alpha)\}.\] It is clear that $B(\alpha)$ is measurable and $\Theta$-invariant. We are interested in the \emph{fiber entropy spectrum} \[\E_{\omega}(\alpha):=h(f|B_{\omega}(\alpha),\omega)\] with $\E_{\omega}(\alpha)=-\infty$ when $B_{\omega}(\alpha)=\varnothing$. We first compute the pressure on Birkhoff level sets. Throughout this subsection, $F$ may be any continuous function. Motivated by the study of topological pressure on level sets in classical multifractal analysis (see \cite{climenhaga1}), we establish the following relation between nonlinear fiber Bowen pressure and the fiber entropy spectrum.
\begin{proposition}\label{cor}
    For $\almost$, \[\pres_{F}(B_{\omega}(\alpha),\omega,\varphi)=\E_{\omega}(\alpha)+F(\alpha)\] holds for all $\alpha\in\R$.
\end{proposition}
\begin{proof}
    Fix $\omega$ for which \eqref{supremumlimit} and \lemref{diameter} and \lemref{countability} hold for both $F$ and the zero function. For $\alpha\notin I$, the level set is empty, so both sides are $-\infty$ by definition. For $\alpha\in I$, define \[Z_{\delta,k,\omega}:=\{x\in B_{\omega}(\alpha)\colon|S_{n}\varphi_{\omega}(x)-n\alpha|<n\delta,n\ge k\}.\] Then $B_{\omega}(\alpha)=\bigcup_{k\ge1}Z_{\delta,k,\omega}$. Let $\U$ be a finite open cover of $X$ and let $r>0$. Choose $N\ge k$ such that $R_{n}(\omega,\diam\U)\le\overline{R}(\omega,\diam\U)+r$ for all $n\ge N$. If a cylinder $X_{\omega}(\bfU)$ of length $n\ge N$ meets $Z_{\delta,k,\omega}$, choose $x$ in their intersection. Then $|S_{n}\varphi_{\omega}(x)/n-\alpha|<\delta$ and hence $|F(S_{n}\varphi_{\omega}(x)/n)-F(\alpha)|\le\rho_{F}(\delta)$. For any $y\in X_{\omega}(\bfU)$, from \eqref{modulusfunction} one has $|F(S_{n}\varphi_{\omega}(y)/n)-F(S_{n}\varphi_{\omega}(x)/n)|\le R_{n}(\omega,\diam\U)$. Taking the supremum over $y$ gives \[F(\alpha)-\rho_{F}(\delta)\le\frac{1}{n}\varphi_{F}(\omega,\bfU)\le F(\alpha)+\rho_{F}(\delta)+R_{n}(\omega,\diam\U).\] Applying the preceding estimates to covers by sufficiently long strings gives \[\pres(Z_{\delta,k,\omega},\omega,0,\U)+F(\alpha)-\rho_{F}(\delta)\le\pres_{F}(Z_{\delta,k,\omega},\omega,\varphi,\U)\] and \[\pres_{F}(Z_{\delta,k,\omega},\omega,\varphi,\U)\le\pres(Z_{\delta,k,\omega},\omega,0,\U)+F(\alpha)+\overline{R}(\omega,\diam\U)+\rho_{F}(\delta)+r.\] Let $r\to0$ and then $\diam\U\to0$. By \eqref{supremumlimit}, the term $\overline{R}(\omega,\diam\U)$ vanishes. By \lemref{countability}(2), we may take the supremum over $k\ge1$ and then let $\delta\to0$ to obtain $\pres_{F}(B_{\omega}(\alpha),\omega,\varphi)=\E_{\omega}(\alpha)+F(\alpha)$ for every such $\omega$. 
\end{proof}
\begin{lemma}\label{lem}
    The following statements hold.

    (1) For $\almost$ and every $\alpha\in\R$,
    \[\inf_{q\in\R}\{\pres(q)-q\alpha\}\ge\E_{\omega}(\alpha).\] In particular, on the same set of full measure, $B_{\omega}(\alpha)=\varnothing$ for every $\alpha\notin R_{\varphi}$.
    
    (2) For each $\alpha\in R_{\varphi}$, \[\E_{\omega}(\alpha)\ge\ent_{e}(\alpha)\] for $\almost$.
\end{lemma}
\begin{proof}
    Taking $F_{q}(t)=qt$ in \propref{cor} and \propref{identity} yields \[\E_{\omega}(\alpha)+q\alpha=\pres_{F_{q}}(B_{\omega}(\alpha),\omega,\varphi)\le\pres_{F_{q}}(X,\omega,\varphi)=\pres(q)\] for each rational $q\in\Q$. Intersect these countably many full-measure sets. Since $q\mapsto\pres(q)-q\alpha$ is continuous, the infima over $\Q$ and $\R$ agree. Hence the upper bound holds simultaneously for all $\alpha\in\R$ on a common set of full measure.

    By \propref{entropy}(2), $\pres(q)-q\alpha\le h_{\tp}(f)+\sup_{\beta\in R_{\varphi}}q(\beta-\alpha)$. If $\alpha>\overline{\alpha}$, let $q\to\infty$. If $\alpha<\underline{\alpha}$, let $q\to-\infty$. In either case the right-hand side tends to $-\infty$. Every nonempty set has nonnegative Bowen entropy. This proves (1).

    If $\ent_{e}(\alpha)=-\infty$, the lower bound is immediate. Now suppose $\ent_{e}(\alpha)>-\infty$. Let $\mu$ be an ergodic measure. The Birkhoff ergodic theorem gives $\mu_{\omega}(B_{\omega}(\alpha))=1$  almost surely whenever $\int_{J}\varphi\,\dd\mu=\alpha$. Applying \lemref{principle} with $F=0$ and $Z=B_{\omega}(\alpha)$, one has $\E_{\omega}(\alpha)\ge h_{\mu}(f)$ for $\almost$. Then $\E_{\omega}(\alpha)\ge\ent_{e}(\alpha)$ by taking a sequence of ergodic measures with average $\alpha$ and entropies converging to $\ent_{e}(\alpha)$.
\end{proof}
\subsection{Conditional variational principle}
The conditional variational principle in classical multifractal analysis can be established by thermodynamic methods \cite{barreira2,climenhaga2} or by using specification properties \cite{takens}. In the random setting, a conditional variational principle under fiber specification was established in \cite{liuliu}. Here we adopt the thermodynamic approach and obtain the following conditional variational principle under the upper semicontinuity of the entropy map and the differentiability of the fiber pressure function.
\begin{theorem}[Conditional variational principle]\label{spectrum}
    Suppose that the entropy map is upper semicontinuous and $\pres$ is differentiable on $\R$. Then for each $\alpha\in R_{\varphi}$, we have $B_{\omega}(\alpha)\neq\varnothing$ and \[\E_{\omega}(\alpha)=\ent(\alpha)=\ent_{e}(\alpha)=\inf_{q\in\R}\{\pres(q)-q\alpha\}\] for $\almost$.
\end{theorem}
\begin{proof}
    Fix $\alpha\in R_{\varphi}$. If $\alpha$ is an interior point, \lemref{ergodicderivative} gives an ergodic measure in $\M(\alpha)$ with entropy $\ent(\alpha)$. If $\alpha$ is an endpoint, including the case in which $R_{\varphi}$ is a singleton, compactness and upper semicontinuity give a maximizer $\mu\in\M(\alpha)$. Since $\alpha$ is an extreme point of $R_{\varphi}$, almost every ergodic component of $\mu$ has average $\alpha$. The entropies of these components are bounded above by $\ent(\alpha)$ and have mean $\ent(\alpha)$ by \propref{decompose}. Hence almost every component has entropy $\ent(\alpha)$. In both cases, \lemref{lem} and \propref{entropy}(3) give, for $\almost$,
    \begin{equation}\label{combine}
        \ent(\alpha)=\ent_{e}(\alpha)\le\E_{\omega}(\alpha)\le\inf_{q\in\R}\{\pres(q)-q\alpha\}=\ent(\alpha).
    \end{equation}
    Since $\ent(\alpha)\ge0$ and the empty set has Bowen entropy $-\infty$ by convention, $B_{\omega}(\alpha)$ is nonempty almost surely.
\end{proof}
\begin{corollary}\label{unique}
    (1) If $(f,\varphi)$ is $C^{1}$-Legendre and $\mu\mapsto h_{\mu}(f)$ is upper semicontinuous, then for each $\alpha\in\introtation$, \[\E_{\omega}(\alpha)=\pres(q(\alpha))-q(\alpha)\alpha=\ent(\alpha)\] for $\almost$, where $q(\alpha)$ is uniquely determined by $\pres'(q(\alpha))=\alpha$.

    (2) If $(f,\varphi)$ is $C^{1}$-regular, then for each $\alpha\in\introtation$, \[\E_{\omega}(\alpha)=h_{\mu_{q(\alpha)}}(f)\] for $\almost$, where $\mu_{q(\alpha)}$ is the unique ergodic equilibrium state for the potential $q(\alpha)\varphi$ satisfying $\int_{J}\varphi\,\dd\mu_{q(\alpha)}=\alpha$ and $h_{\mu_{q(\alpha)}}(f)=\ent(\alpha)$.
\end{corollary}
\begin{proof}
    (1) Fix $\alpha\in\introtation$. \thmref{spectrum} gives the asserted equality for $\almost$. Since $\pres$ is strictly convex and $\pres'(q(\alpha))=\alpha$, the function $q\mapsto\pres(q)-q\alpha$ has a unique minimizer at $q(\alpha)$.

    (2) Fix $\alpha\in\introtation$ and set $q=q(\alpha)$. By \propref{regularity} and \lemref{lem}, for $\almost$, $\ent(\alpha)=\ent_{e}(\alpha)\le\E_{\omega}(\alpha)\le\pres(q)-q\alpha=h_{\mu_{q}}(f)=\ent(\alpha)$. This proves the claim.
\end{proof}
\begin{corollary}
    Suppose that $(f,\varphi)$ is $C^{1}$-regular and $F\in C^{1}(\R)$ is concave on $R_{\varphi}$. Let $\alpha_{*}$ maximize $\F_{F}$. Then almost surely $\mu_{q(\alpha_{*}),\omega}(B_{\omega}(\alpha_{*}))=1$ and $\alpha_{*}$ is the unique maximizer of $\E_{\omega}+F$ on $R_{\varphi}$ with maximum $\pres_{F}(f,\varphi)$.
\end{corollary}
\begin{proof}
    \thmref{C1regular} gives a unique maximizer $\alpha_{*}$ of $\F_{F}$ and a unique ergodic equilibrium state $\mu_{q(\alpha_{*})}$ for $q(\alpha_{*})\varphi$ with $h_{\mu_{q(\alpha_{*})}}(f)=\ent(\alpha_{*})$. The Birkhoff ergodic theorem gives $\mu_{q(\alpha_{*}),\omega}(B_{\omega}(\alpha_{*}))=1$ for $\almost$. Since $\ent$ is upper semicontinuous and concave, \propref{entropy}(2) and the Fenchel--Moreau theorem give $\ent(\alpha)=\inf_{q\in\R}\{\pres(q)-q\alpha\}$ on $R_{\varphi}$. By \lemref{lem}(1), almost surely $\E_{\omega}\le\ent$ simultaneously for all $\alpha\in R_{\varphi}$, while \corref{unique}(2) gives equality at $\alpha_{*}$ almost surely. By \propref{nonlinearspectrum} and uniqueness, the maximum is attained at $\alpha_{*}$.
\end{proof}
\subsection{Multifractal representation and inversion}
We return to the standing assumptions. The representation below uses the bounds in \secref{sec5.2} directly and does not require the hypotheses of \thmref{spectrum}.
\begin{theorem}[Multifractal representation]\label{representation}
    Suppose that either the pair $(f,\varphi)$ has an abundance of ergodic measures or $F$ is convex. Then \[\pres_{F}(f,\varphi)=\sup_{\alpha\in R_{\varphi}}\{\ent(\alpha)+F(\alpha)\}=\sup_{\alpha\in R_{\varphi}}\{\E_{\omega}(\alpha)+F(\alpha)\}=\sup_{\alpha\in R_{\varphi}}\pres_{F}(B_{\omega}(\alpha),\omega,\varphi)\] for $\almost$.
\end{theorem}
\begin{proof}
    The first equality follows from \propref{nonlinearspectrum}. By \propref{identity}, \propref{cor} and monotonicity of fiber Bowen pressure, for $\almost$ and every $\alpha\in R_{\varphi}$, \[\E_{\omega}(\alpha)+F(\alpha)=\pres_{F}(B_{\omega}(\alpha),\omega,\varphi)\le\pres_{F}(X,\omega,\varphi).\] Using the nonlinear variational principle for ergodic measures, choose a sequence of ergodic measures $\{\mu_{k}\}_{k\ge1}$ such that \[\lim_{k\to\infty}\left(h_{\mu_{k}}(f)+F\left(\int_{J}\varphi\,\dd\mu_{k}\right)\right)=\pres_{F}(f,\varphi).\] Apply \lemref{lem} at the countably many levels $\alpha_{k}=\int_{J}\varphi\,\dd\mu_{k}$. On the intersection of the resulting full-measure sets, $\E_{\omega}(\alpha_{k})\ge h_{\mu_{k}}(f)$ for every $k\ge1$. Taking the supremum over $k$ gives the lower bound. Hence $\pres_{F}(f,\varphi)=\sup_{\alpha\in R_{\varphi}}\{\E_{\omega}(\alpha)+F(\alpha)\}$. Using \propref{cor} establishes the third equality.
\end{proof}
In classical multifractal formalism, the Legendre transform of the pressure function is closely related to the concave hull of the entropy spectrum \cite{climenhaga}. One may therefore ask whether allowing arbitrary continuous nonlinearities provides additional information about the spectrum. For a bounded-above function $g\colon R_{\varphi}\to[-\infty,\infty)$ that is not identically $-\infty$, define its \emph{upper semicontinuous envelope} relative to $R_{\varphi}$ by \[\widetilde{g}(\alpha):=\lim_{\epsilon\to0}\sup\{g(\beta)\colon\beta\in R_{\varphi},|\beta-\alpha|<\epsilon\}.\] Denote by $\overline{g}$ its least upper semicontinuous concave majorant \[\overline{g}(\alpha):=\inf\{k(\alpha)\colon k\ge g, k\text{ is upper semicontinuous and concave on }R_{\varphi}\}.\] If the pair $(f,\varphi)$ has an abundance of ergodic measures, we can use \thmref{vp} to define $\pres_{F}(f,\varphi)$ for $F\in C(R_{\varphi})$ using any continuous extension to $\R$. The resulting pressure is independent of the extension.
\begin{theorem}\label{envelope}
    For $\almost$, the following statements hold for every $\alpha\in R_{\varphi}$.

    (1) Under the standing assumptions, \[\overline{\E}_{\omega}(\alpha)=\overline{\ent}_{e}(\alpha)=\overline{\ent}(\alpha)=\inf_{q\in\R}\{\pres(q)-q\alpha\}.\]

    (2) If the pair $(f,\varphi)$ has an abundance of ergodic measures, then
    \begin{equation*}
        \begin{aligned}
            \widetilde{\E}_{\omega}(\alpha)&=\widetilde{\ent}_{e}(\alpha)=\widetilde{\ent}(\alpha) \\
            &=\inf_{F\in C(R_{\varphi})}\{\pres_{F}(f,\varphi)-F(\alpha)\} \\
            &=\inf_{q\in\R}\{\pres(q)-q\alpha\}.
        \end{aligned}
    \end{equation*}
\end{theorem}
\begin{proof}
    For $g\in\{\ent,\ent_{e},\E_{\omega}\}$, write $\Lambda_{g}(F)=\sup_{\alpha\in R_{\varphi}}\{g(\alpha)+F(\alpha)\}$ for $F\in C(R_{\varphi})$. For each rational $q$, the function $F_{q}(t)=qt$ is convex. \thmref{vp} and \thmref{representation} therefore give $\pres(q)=\Lambda_{g}(F_{q})$ for all three choices of $g$ on a common set of full measure, obtained by intersecting over $q\in\Q$. Fix $\omega$ in this set. At $q=0$ we obtain $\sup_{R_{\varphi}}g=h_{\tp}(f)<\infty$. Thus each $\Lambda_{g}$ is finite and Lipschitz in the uniform norm. Since $R_{\varphi}$ is compact and $\pres$ is continuous, the equality extends to every $q\in\R$. Extend $-g$ by $\infty$ outside $R_{\varphi}$. Its convex conjugate is $\pres$, so \[\overline{g}(\alpha)=-(-g)^{**}(\alpha)=\inf_{q\in\R}\{\pres(q)-q\alpha\}.\] This proves (1).

    Now assume the abundance property. For $g\in\{\ent,\ent_{e},\E_{\omega}\}$, by \thmref{vp} and \thmref{representation} again, we may restrict the full-measure set in (1) so that
    \begin{equation}\label{equal}
        \pres_{F}(f,\varphi)=\Lambda_{g}(F)
    \end{equation}
    almost surely. Choose a countable dense subset of $C(R_{\varphi})$ containing the zero function, fix one continuous extension of each member, and intersect the corresponding sets of full measure. Fix $\omega$ in this intersection. \eqref{equal} with $F=0$ gives $\sup_{R_{\varphi}}g=h_{\tp}(f)<\infty$. Both sides of \eqref{equal} are therefore finite and Lipschitz in the uniform norm by \thmref{vp}. Thus \eqref{equal} holds for every $F\in C(R_{\varphi})$. Fix $\omega$ in this set and $\alpha\in R_{\varphi}$. By continuity of $F$, \[\widetilde{g}(\alpha)\le\inf_{F\in C(R_{\varphi})}\{\Lambda_{g}(F)-F(\alpha)\}.\] Conversely, let $F_{n,\alpha}(t)=-n|t-\alpha|$. For every $\delta>0$, we have
    \begin{equation*}
        \begin{aligned}
            \widetilde{g}(\alpha)&\le\Lambda_{g}(F_{n,\alpha}) \\
            &\le\max\left\{\sup_{\beta\in R_{\varphi},|\beta-\alpha|<\delta}g(\beta),h_{\tp}(f)-n\delta\right\}.
        \end{aligned}
    \end{equation*} Letting $n\to\infty$ and then $\delta\to0$ gives \[\widetilde{g}(\alpha)=\lim_{n\to\infty}\Lambda_{g}(F_{n,\alpha})=\inf_{F\in C(R_{\varphi})}\{\Lambda_{g}(F)-F(\alpha)\}.\] The equality holds for any bounded-above $g$ on $R_{\varphi}$ that is not identically $-\infty$. Applying it to \eqref{equal} identifies the three upper semicontinuous envelopes with the same infimum over $F\in C(R_{\varphi})$.

    By \propref{entropy}(1), $\ent$ is concave, so the closure of its hypograph is convex. Thus $\widetilde{\ent}=\overline{\ent}$. Part (1) now gives the last equality in (2).
\end{proof}
Under the abundance property, $\pres$ determines the entire nonlinear pressure family. Indeed, for continuous $F\colon\R\to\R$, replacing $\ent$ by $\widetilde{\ent}$ in \eqref{equal} preserves the pressure, \[\pres_{F}(f,\varphi)=\sup_{\alpha\in R_{\varphi}}\{\widetilde{\ent}(\alpha)+F(\alpha)\}=\sup_{\alpha\in R_{\varphi}}\left\{\inf_{q\in\R}\{\pres(q)-q\alpha\}+F(\alpha)\right\}.\] In particular, the family of nonlinear fiber topological pressures and the classical fiber pressure function determine the same upper semicontinuous envelope of the entropy spectrum. We state a criterion for abundance.
\begin{corollary}\label{abundanceproperty}
    The following conditions are equivalent.

    (1) The pair $(f,\varphi)$ has the abundance property.

    (2) $\widetilde{\ent}=\widetilde{\ent}_{e}$ on $R_{\varphi}$.

    (3) $\widetilde{\ent}_{e}$ is concave on $R_{\varphi}$.
\end{corollary}
\begin{proof}
    \thmref{envelope}(2) gives (1) $\Rightarrow$ (2). By concavity of $\ent$ and part (1) of that theorem, $\overline{\ent}_{e}=\overline{\ent}=\widetilde{\ent}$. Hence (2) implies (3). Conversely, if $\widetilde{\ent}_{e}$ is concave, it is an upper semicontinuous concave majorant of $\ent_{e}$, so $\widetilde{\ent}_{e}\le\overline{\ent}_{e}\le\widetilde{\ent}_{e}$. This proves (3) $\Rightarrow$ (2). To prove (2) $\Rightarrow$ (1), let $\mu\in\M_{\prob}(f)$, $h<h_{\mu}(f)$ and $\epsilon>0$. Put $\alpha=\int_{J}\varphi\,\dd\mu$. Since \[\widetilde{\ent}_{e}(\alpha)=\widetilde{\ent}(\alpha)\ge\ent(\alpha)\ge h_{\mu}(f)>h,\] there exists $\beta\in R_{\varphi}$ with $|\beta-\alpha|<\epsilon$ and $\ent_{e}(\beta)>h$. Choose an ergodic $\nu\in\M(\beta)$ with $h<h_{\nu}(f)$. This proves the abundance property.
\end{proof}
The following example shows that the nonlinear pressure family need not determine the exact entropy spectrum or the existence of nonlinear equilibrium states. It also illustrates that \thmref{representation} may hold even when the conditional variational principle fails.
\begin{example}\label{ex}
    Let $(\Omega,\F,\prob,\theta)$ be the trivial base system, that is, $\Omega=\{\omega\}$, $\prob=\delta_{\omega}$ and $\theta=\id$. Thus the random dynamical system reduces to a deterministic one. Let $\Sigma=\{0,1\}^{\N}$ and let $\sigma$ denote the left shift map. Consider the compact metric space \[X=\{(tx,t)\colon x\in\Sigma,t\in[-1,1]\}\] and the continuous map $T\colon X\to X$ given by $T(tx,t)=(t\sigma x,t)$. We view $X$ as a subspace of $[-1,1]^{\N}\times[-1,1]$ with the product topology, where $tx=(tx_{j})_{j\ge1}$. For each $t\in[0,1]$, let $X_{t}=\{(tx,t)\colon x\in\Sigma\}$. The restriction of $T$ to $X_{t}$ is topologically conjugate to the full shift whenever $t\neq0$, whereas $X_{0}$ consists of a single fixed point. Since every ergodic measure is concentrated on some $X_{t}$, we have $h_{\tp}(T)=\log2$. For $t\neq0$, denote by $\mu_{t}$ the unique measure of maximal entropy on $X_{t}$. Consider the continuous potentials \[\varphi(tx,t)=|t|,\quad\quad\psi(tx,t)=\frac{t+1}{2}.\] Clearly, $R_{\varphi}=R_{\psi}=[0,1]$. Since $T$ preserves the second coordinate, $B_{\varphi}(\alpha)=X_{-\alpha}\cup X_{\alpha}$ and $B_{\psi}(\alpha)=X_{2\alpha-2}$. Consequently, \[\E_{\varphi}(\alpha)=\ent_{\varphi}(\alpha)=\ent_{\varphi,e}(\alpha)=
    \begin{cases}
        0, &\alpha=0,\\
        \log2, &\alpha\in(0,1],
    \end{cases}\] and \[\E_{\psi}(\alpha)=\ent_{\psi,e}(\alpha)=
    \begin{cases}
        0, &\alpha=\frac{1}{2},\\
        \log2, &\alpha\neq\frac{1}{2}.
    \end{cases}\] On the other hand, for every $\alpha\in[0,1]$, the invariant measure $\nu_{\alpha}=(1-\alpha)\mu_{-1}+\alpha\mu_{1}$ satisfies $\int_{X}\psi\,\dd\nu_{\alpha}=\alpha$ and $h_{\nu_{\alpha}}(T)=\log2$. Thus $\ent_{\psi}(\alpha)=\log2$. In particular, $\E_{\psi}(1/2)=0<\ent_{\psi}(1/2)=\log2$. Since $\widetilde{\ent}_{\varphi,e}=\widetilde{\ent}_{\psi,e}=\log2$, both pairs have the abundance property by \corref{abundanceproperty}. It follows that \[\pres_{F}(T,\varphi)=\pres_{F}(T,\psi)=\log2+\sup_{\alpha\in[0,1]}F(\alpha)\] for every $F\in C(\R)$, although their entropy spectra differ.
    
    For $F(t)=-t^{2}$, both pressures equal $\log2$. An equilibrium state must therefore have entropy $\log2$ and zero average. For $\varphi$, zero average forces the measure to be supported on $X_{0}$, which is impossible for a measure of maximal entropy. For $\psi$, the unique nonlinear equilibrium state is $\mu_{-1}$.

    Finally, for $F(t)=-(t-1/2)^{2}$, the measure $\nu_{1/2}$ is a nonlinear equilibrium state for $(F,\psi)$. However, no ergodic equilibrium state exists, since every ergodic measure with $\psi$-average $1/2$ is supported on $X_{0}$.
\end{example}

\appendix
\section{Ergodic decomposition of fiber measure-theoretic entropy}\label{appendix}
Let $\G:=\pi_{\Omega}^{-1}\F$ be a $\sigma$-algebra on $J$, and let $\mu\in\M_{\prob}(f)$. Let $\xi=\{A_{1},\ldots,A_{k}\}$ be a finite measurable partition of $J$. Suppose that $\A$ is a sub-$\sigma$-algebra of $\F\otimes\B$. Define \[H_{\mu}(\xi\mid\A):=-\int_{J}\sum_{i=1}^{k}\mathbb{E}_{\mu}(\ind_{A_{i}}\mid\A)\log\mathbb{E}_{\mu}(\ind_{A_{i}}\mid\A)\,\dd\mu\] with the convention $0\log0=0$. In particular, when $\A=\G$, $H_{\mu}(\xi\mid\G)=\int_{\Omega}H_{\mu_{\omega}}(\xi_{\omega})\,\probinte$. Set $\xi^{(n)}:=\bigvee_{j=0}^{n-1}\Theta^{-j}\xi$. For $\A$ satisfying $\Theta^{-1}\A=\A\mod\mu$, by subadditivity of conditional entropy and Fekete's lemma, we have $h_{\mu}(\Theta,\xi\mid\A)=\lim_{n\to\infty}\frac{1}{n}H_{\mu}(\xi^{(n)}\mid\A)=\inf_{n\ge1}\frac{1}{n}H_{\mu}(\xi^{(n)}\mid\A)$. Then define $h_{\mu}(f,\xi):=h_{\mu}(\Theta,\xi\mid\G)$ and $h_{\mu}(f):=\sup_{\xi}h_{\mu}(f,\xi)$, where the supremum is taken over all finite partitions $\xi$ of $J$.

We use the following standard properties of conditional entropy for finite partitions $\xi,\eta$.

(1) $H_{\mu}(\xi\vee\eta\mid\A)\le H_{\mu}(\xi\mid\A)+H_{\mu}(\eta\mid\A)$.

(2) If $\A\subseteq\B$, then $H_{\mu}(\xi\mid\B)\le H_{\mu}(\xi\mid\A)$.

(3) $H_{\mu}(\xi\vee\eta\mid\A)=H_{\mu}(\eta\mid\A)+H_{\mu}(\xi\mid\A\vee\sigma(\eta))$, where $\sigma(\eta)$ denotes the $\sigma$-algebra generated by $\eta$. In particular, \[H_{\mu}(\xi\mid\A\vee\sigma(\eta))\le H_{\mu}(\xi\mid\A)\le H_{\mu}(\xi\mid\A\vee\sigma(\eta))+H_{\mu}(\eta).\]

(4) If $\{\A_{k}\}_{k\ge1}$ is a sequence of sub-$\sigma$-algebras increasing to $\A$ and $\A=\sigma(\bigcup_{k\ge1}\A_{k})\mod\mu$, then $\lim_{k\to\infty}H_{\mu}(\xi\mid\A_{k})=H_{\mu}(\xi\mid\A)$.

Since $(X,d)$ is a compact metric space, its Borel $\sigma$-algebra $\B$ is countably generated. Thus, there is a sequence of increasing finite Borel partitions $\{\mathcal{Q}_{k}\}_{k\ge1}$ such that $\sigma(\bigcup_{k\ge1}\mathcal{Q}_{k})=\B$. Lift them to partitions on $J$ by $\xi_{k}:=\{\Omega\times B\colon B\in\mathcal{Q}_{k}\}$ for each $k\ge1$. Then $\G\vee\sigma(\bigcup_{k\ge1}\xi_{k})=\F\otimes\B$ is the product $\sigma$-algebra on $J$ and $h_{\mu}(f)=\lim_{k\to\infty}h_{\mu}(f,\xi_{k})$. Indeed, $h_{\mu}(f,\xi)\le h_{\mu}(f,\xi_{k})+H_{\mu}(\xi\mid\G\vee\sigma(\xi_{k}))$. Since $\G\vee\sigma(\bigcup_{k\ge1}\xi_{k})=\F\otimes\B$, the second term tends to zero as $k\to\infty$, and the limit follows.

Let $\I_{\mu}:=\{A\in\F\otimes\B\colon\Theta^{-1}A=A\mod\mu\}$. The base space $(\Omega,\F,\prob)$ is a complete Lebesgue probability space and $X$ is a compact metric space. Hence $(J,\F\otimes\B,\mu)$ is countably generated modulo null sets. There is a sequence of increasing finite partitions $\{\eta_{k}\}_{k\ge1}$ of $J$ measurable with respect to $\I_{\mu}$ such that $\sigma(\bigcup_{k\ge1}\eta_{k})=\I_{\mu}\mod\mu$.

On the standard Borel model of \secref{sec2}, decompose $\mu$ into ergodic invariant probabilities $\nu$ with law $\tau_{\mu}$. Choose a countable algebra $\mathcal{D}$ generating $\F_{0}$. By the Birkhoff ergodic theorem, the base averages of $\ind_{D}$ converge to $\prob_{0}(D)$ for all $D\in\mathcal{D}$ on a set of full $\mu$-measure. This set has full $\nu$-measure for $\tau_{\mu}$-a.e. $\nu$. For each such $\nu$, invariance and dominated convergence yield $\nu(D\times X)=\prob_{0}(D)$ for every $D\in\mathcal{D}$. The monotone class theorem gives $(\pi_{\Omega})_{*}\nu=\prob_{0}$. Every set in $\F\otimes\B$ agrees with a set in $\F_{0}\otimes\B$ outside a strip $N\times X$, where $N\in\F_{0}$ and $\prob_{0}(N)=0$. This holds for rectangles and is preserved under complements and countable unions. Thus each component with marginal $\prob_{0}$ extends uniquely to the product with the completed base. This identification preserves invariance, ergodicity and conditional entropy.

For each finite partition $\zeta$, the conditional probabilities of its atoms given $\I_{\mu}$ are the corresponding component probabilities. This gives $H_{\mu}(\zeta\mid\I_{\mu})=\int_{\M_{\prob}^{e}(f)}H_{\nu}(\zeta)\,\dd\tau_{\mu}(\nu)$. Apply this identity to $\xi\vee\beta$ and $\beta$, then subtract. The chain rule gives $H_{\mu}(\xi\mid\I_{\mu}\vee\sigma(\beta))=\int_{\M_{\prob}^{e}(f)}H_{\nu}(\xi\mid\beta)\,\dd\tau_{\mu}(\nu)$. Now choose an increasing sequence of finite partitions $\{\beta_{k}\}_{k\ge1}$ that is $\G$-measurable and satisfies $\sigma(\bigcup_{k\ge1}\beta_{k})=\G\mod\mu$. Since almost every ergodic component has marginal $\prob$, the same sequence of lifted base partitions generates $\G$ modulo $\nu$ for $\tau_{\mu}$-a.e. $\nu$. The martingale convergence theorem implies that $\lim_{k\to\infty}H_{\mu}(\xi\mid\I_{\mu}\vee\sigma(\beta_{k}))=H_{\mu}(\xi\mid\I_{\mu}\vee\G)$ and $\lim_{k\to\infty}H_{\nu}(\xi\mid\beta_{k})=H_{\nu}(\xi\mid\G)$. Since $0\le H_{\nu}(\xi\mid\beta_{k})\le\log\#\xi$, the dominated convergence theorem gives \[H_{\mu}(\xi\mid\G\vee\I_{\mu})=\int_{\M_{\prob}^{e}(f)}H_{\nu}(\xi\mid\G)\,\dd\tau_{\mu}(\nu).\]

We prove the ergodic decomposition formula.
\begin{proposition}\label{decompose}
    For every $\mu\in\M_{\prob}(f)$ with ergodic decomposition $\mu=\int_{\M_{\prob}^{e}(f)}\nu\,\dd\tau_{\mu}(\nu)$, one has \[h_{\mu}(f)=\int_{\M_{\prob}^{e}(f)}h_{\nu}(f)\,\dd\tau_{\mu}(\nu).\]
\end{proposition}
\begin{proof}
    Let $\xi$ be a fixed finite measurable partition of $J$. Define $\A_{k}=\G\vee\sigma(\eta_{k})$, where $\eta_{k}$ is an $\I_{\mu}$-measurable finite partition such that $\sigma(\bigcup_{k\ge1}\eta_{k})=\I_{\mu}\mod\mu$. By property (3), \[H_{\mu}(\xi^{(n)}\mid\A_{k})\le H_{\mu}(\xi^{(n)}\mid\G)\le H_{\mu}(\xi^{(n)}\mid\A_{k})+H_{\mu}(\eta_{k}).\] Dividing all three terms by $n$ and letting $n\to\infty$, we obtain $h_{\mu}(\Theta,\xi\mid\G)=h_{\mu}(\Theta,\xi\mid\A_{k})$. Since each $\A_{k}$ is invariant, subadditivity gives \[h_{\mu}(\Theta,\xi\mid\G)=\inf_{k\ge1}\inf_{n\ge1}\frac{1}{n}H_{\mu}(\xi^{(n)}\mid\A_{k})=\inf_{n\ge1}\frac{1}{n}H_{\mu}(\xi^{(n)}\mid\G\vee\I_{\mu})=h_{\mu}(\Theta,\xi\mid\G\vee\I_{\mu}).\] Apply the component identity to $\xi^{(n)}$, divide by $n$ and use dominated convergence, since $0\le n^{-1}H_{\nu}(\xi^{(n)}\mid\G)\le\log\#\xi<\infty$. This gives $h_{\mu}(f,\xi)=\int_{\M_{\prob}^{e}(f)}h_{\nu}(f,\xi)\,\dd\tau_{\mu}(\nu)$. Finally, apply this equality to $\xi_{k}$ and use the monotone convergence theorem as $k\to\infty$. This completes the proof.
\end{proof}

\section*{Acknowledgements}
The author thanks Yuya Arima for valuable discussions on multifractal analysis. This work was financially supported by JST SPRING, Grant Number JPMJSP2125. The author would like to thank the ``THERS Make New Standards Program for the Next Generation Researchers''.

\bibliography{reference}

@article{bowen,
  author = {R. Bowen},
  journal = {Transactions of the American Mathematical Society},
  title = {Topological entropy for noncompact sets},
  volume = {184},
  year = {1973},
  pages = {125-136}
}

@article{pesin,
  author = {Ya. B. Pesin and B. S. Pitskel'},
  journal = {Functional Analysis and Its Applications},
  title = {Topological pressure and the variational principle for noncompact sets},
  volume = {18},
  year = {1984},
  pages = {307-318}
}

@article{ma,
  author = {W. Ma and Y. Zhao and H. Zhu},
  title = {Topological pressure for dynamical systems with nonhomogeneous time},
  year = {2026},
  journal = {Banach Journal of Mathematical Analysis},
  volume = {20},
  number = {2},
  pages = {28}
}

@article{buzzi,
  author = {J. Buzzi and B. Kloeckner and R. Leplaideur},
  journal = {Annales Henri Lebesgue},
  title = {Nonlinear thermodynamical formalism},
  volume = {6},
  year = {2023},
  pages = {1429-1477}
}

@article{barreira,
  author = {L. Barreira and C. Holanda},
  journal = {Journal of Statistical Physics},
  number = {2},
  title = {Higher-dimensional nonlinear thermodynamic formalism},
  volume = {187},
  year = {2022},
  pages = {18}
}

@article{barreira1,
  author = {L. Barreira and C. Holanda},
  journal = {Dynamical Systems},
  number = {4},
  title = {Nonlinear thermodynamic formalism for flows},
  volume = {37},
  year = {2022},
  pages = {603-629}
}

@article{bogen1,
  author = {T. Bogensch\"{u}tz},
  journal = {Random \& Computational Dynamics},
  number = {1},
  title = {Entropy, pressure, and a variational principle for random dynamical systems},
  volume = {1},
  year = {1992},
  pages = {99-116}
}

@article{liu,
  author = {P.-D. Liu},
  journal = {Ergodic Theory and Dynamical Systems},
  number = {5},
  title = {Dynamics of random transformations: smooth ergodic theory},
  volume = {21},
  year = {2001},
  pages = {1279-1319}
}

@incollection{kifer1,
  author = {Y. Kifer},
  journal = {American Mathematical Society Translations: Series 2},
  title = {On the topological pressure for random bundle transformations},
  volume = {202},
  year = {2001},
  pages = {197-214},
  booktitle = {Topology, Ergodic Theory, Real Algebraic Geometry},
  publisher = {American Mathematical Society},
  series = {American Mathematical Society Translations, Series 2}
}

@article{zhu2,
  author = {Y. Zhu},
  journal = {Acta Mathematica Sinica, English Series},
  number = {6},
  title = {Two notes on measure-theoretic entropy of random dynamical systems},
  volume = {25},
  year = {2009},
  pages = {961-970}
}

@book{castaing,
  author = {C. Castaing and M. Valadier},
  publisher = {Springer-Verlag},
  title = {Convex Analysis and Measurable Multifunctions},
  year = {1977}
}

@article{wang,
  author = {X. Wang and Z. Zhang and Y. Zhu},
  journal = {Acta Mathematica Sinica, English Series},
  number = {10},
  title = {On entropy, pressure and variational principle for random dynamical systems over $\mathbb{Z}^k$-actions},
  volume = {41},
  year = {2025},
  pages = {2686-2706}
}

@article{yang,
  author = {J. Yang and E. Chen and X. Zhou},
  journal = {Journal of Difference Equations and Applications},
  number = {2},
  title = {Variational principle for nonlinear weighted topological pressure},
  volume = {31},
  year = {2025},
  pages = {188-208}
}

@article{ding,
  author = {B. Ding and T. Wang},
  journal = {Dynamical Systems},
  number = {1},
  title = {Some variational principles for nonlinear topological pressure},
  volume = {40},
  year = {2025},
  pages = {35-55}
}

@article{zhu3,
  author = {J. Zhu and R. Zou},
  journal = {Journal of Information and Computing Science},
  number = {1},
  title = {A variational principle for nonlinear local pressure},
  volume = {20},
  year = {2025},
  pages = {61-82}
}

@book{rockafellar,
  author = {R. T. Rockafellar},
  publisher = {Princeton University Press},
  title = {Convex Analysis},
  year = {1970}
}

@article{stadlbauer,
  author = {M. Stadlbauer and S. Suzuki and P. Varandas},
  journal = {Communications in Mathematical Physics},
  number = {1},
  title = {Thermodynamic formalism for random non-uniformly expanding maps},
  volume = {385},
  year = {2021},
  pages = {369-427}
}

@article{takens,
  author = {F. Takens and E. Verbitskiy},
  journal = {Ergodic Theory and Dynamical Systems},
  number = {1},
  title = {On the variational principle for the topological entropy of certain non-compact sets},
  volume = {23},
  year = {2003},
  pages = {317-348}
}

@article{kucherenko,
  author = {T. Kucherenko},
  journal = {Discrete and Continuous Dynamical Systems},
  number = {12},
  title = {Nonlinear thermodynamic formalism through the lens of rotation theory},
  volume = {44},
  year = {2024},
  pages = {3760-3773}
}

@article{jenkinson,
  author = {O. Jenkinson},
  journal = {Transactions of the American Mathematical Society},
  number = {9},
  title = {Rotation, entropy, and equilibrium states},
  volume = {353},
  year = {2001},
  pages = {3713-3739}
}

@article{geller,
  author = {W. Geller and M. Misiurewicz},
  journal = {Transactions of the American Mathematical Society},
  number = {7},
  title = {Rotation and entropy},
  volume = {351},
  year = {1999},
  pages = {2927-2948}
}

@article{mi,
  author = {Z. Mi and C. Wang and Q. Wang},
  journal = {Discrete and Continuous Dynamical Systems - Series S},
  title = {Higher-dimensional nonlinear thermodynamic formalism for almost additive sequences},
  volume = {33},
  year = {2027},
  pages = {139-156}
}

@article{leplaideur,
  author = {R. Leplaideur and F. Watbled},
  journal = {Bulletin de la Soci\'{e}t\'{e} Math\'{e}matique de France},
  number = {2},
  title = {Generalized {C}urie-{W}eiss model and quadratic pressure in ergodic theory},
  volume = {147},
  year = {2019},
  pages = {197-219}
}

@article{leplaideur2,
  author = {R. Leplaideur and F. Watbled},
  journal = {Journal of Statistical Physics},
  number = {1},
  title = {Curie-{W}eiss type models for general spin spaces and quadratic pressure in ergodic theory},
  volume = {181},
  year = {2020},
  pages = {263-292}
}

@article{liuliu,
  author = {N. Liu and X. Liu},
  journal = {Journal of Differential Equations},
  title = {On the variational principle for a class of skew product transformations},
  volume = {442},
  year = {2025},
  pages = {113498}
}

@article{feng,
  author = {D.-J. Feng and L. Shu},
  journal = {Ergodic Theory and Dynamical Systems},
  number = {3},
  title = {Multifractal analysis for disintegrations of {G}ibbs measures and conditional {B}irkhoff averages},
  volume = {29},
  year = {2009},
  pages = {885-918},
}

@article{barany,
  author = {B. B\'{a}r\'{a}ny and M. Rams and R. Shi},
  journal = {Discrete and Continuous Dynamical Systems},
  number = {5},
  title = {On the multifractal spectrum of weighted {B}irkhoff averages},
  volume = {42},
  year = {2022},
  pages = {2461-2497}
}

@article{fenghuang,
  author = {D.-J. Feng and W. Huang},
  journal = {Communications in Mathematical Physics},
  number = {1},
  title = {Lyapunov spectrum of asymptotically sub-additive potentials},
  volume = {297},
  year = {2010},
  pages = {1-43}
}

@article{climenhaga,
  author = {V. Climenhaga},
  journal = {Electronic Research Announcements},
  title = {Multifractal formalism derived from thermodynamics for general dynamical systems},
  volume = {17},
  year = {2010},
  pages = {1-11}
}

@article{barreira2,
  author = {L. Barreira and B. Saussol},
  journal = {Transactions of the American Mathematical Society},
  number = {10},
  title = {Variational principles and mixed multifractal spectra},
  volume = {353},
  year = {2001},
  pages = {3919-3944}
}

@article{barreira3,
  author = {L. Barreira and B. Saussol and J. Schmeling},
  journal = {Journal de Math\'{e}matiques Pures et Appliqu\'{e}es},
  number = {1},
  title = {Higher-dimensional multifractal analysis},
  volume = {81},
  year = {2002},
  pages = {67-91}
}

@article{climenhaga1,
  author = {V. Climenhaga},
  journal = {Nonlinearity},
  number = {1},
  title = {Topological pressure of simultaneous level sets},
  volume = {26},
  year = {2013},
  pages = {241-268}
}

@article{climenhaga2,
  author = {V. Climenhaga},
  journal = {Ergodic Theory and Dynamical Systems},
  number = {5},
  title = {The thermodynamic approach to multifractal analysis},
  volume = {34},
  year = {2014},
  pages = {1409-1450}
}
\bibliographystyle{alpha}

\end{document}